\newif\ifelsevierpreprint
\IfFileExists{elsarticle.cls}{\elsevierpreprinttrue}{}

\ifelsevierpreprint
  \documentclass[final,12pt,3p,nopreprintline]{elsarticle}
\else
  \documentclass[11pt]{article}
  \usepackage[margin=1in]{geometry}
\fi

\usepackage{array}
\usepackage{amsmath,amssymb,amsthm}
\usepackage{mathtools,enumitem}
\usepackage{booktabs,needspace}
\IfFileExists{lmodern.sty}{\usepackage{lmodern}}{}
\ifelsevierpreprint
  \usepackage{microtype}
\fi
\usepackage{xcolor}
\definecolor{linkink}{RGB}{24,66,106}
\usepackage[colorlinks=true,allcolors=linkink,bookmarksnumbered=true]{hyperref}
\makeatletter
\renewcommand*\l@section[2]{\@dottedtocline{1}{0em}{1.7em}{#1}{#2}}
\makeatother

\theoremstyle{plain}
\newtheorem{theorem}{Theorem}[section]
\newtheorem{proposition}[theorem]{Proposition}
\newtheorem{lemma}[theorem]{Lemma}
\newtheorem{corollary}[theorem]{Corollary}
\theoremstyle{definition}
\newtheorem{example}[theorem]{Example}

\numberwithin{equation}{section}

\newcommand{\g}{\mathfrak{g}}
\newcommand{\hh}{\mathfrak{h}}
\newcommand{\mm}{\mathfrak{m}}
\newcommand{\bb}{\mathfrak{b}}
\newcommand{\rr}{\mathfrak{r}}
\newcommand{\s}{\mathfrak{s}}
\newcommand{\ttt}{\mathfrak{t}}
\newcommand{\nn}{\mathfrak{n}}
\newcommand{\aaa}{\mathfrak{a}}
\newcommand{\cc}{\mathfrak{c}}
\newcommand{\dd}{\mathfrak{d}}
\newcommand{\zz}{\mathfrak{z}}
\newcommand{\sll}{\mathfrak{sl}}
\newcommand{\so}{\mathfrak{so}}
\newcommand{\R}{\mathbb{R}}
\newcommand{\rR}{\mathrm{R}}
\newcommand{\Z}{\mathbb{Z}}
\newcommand{\Au}{\mathcal{A}_u}
\newcommand{\proofstep}[2]{%
  \par\smallskip\Needspace{3.4\baselineskip}%
  \noindent\textbf{Step~#1.}\enspace\emph{#2.}\enspace\ignorespaces}
\newcommand{\FC}{\mathcal{F}}
\DeclareMathOperator{\Ad}{Ad}
\DeclareMathOperator{\ad}{ad}
\newcommand{\Adbar}{\overline{\Ad}}
\newcommand{\adbar}{\overline{\ad}}
\DeclareMathOperator{\GL}{GL}
\DeclareMathOperator{\SO}{SO}
\DeclareMathOperator{\SL}{SL}
\DeclareMathOperator{\End}{End}
\DeclareMathOperator{\Hom}{Hom}
\DeclareMathOperator{\rad}{rad}
\DeclareMathOperator{\tr}{tr}
\DeclareMathOperator{\Id}{Id}
\DeclareMathOperator{\im}{Im}
\DeclareMathOperator{\comp}{comp}
\DeclareMathOperator{\Vect}{Span}

\let\TextPolishL\L
\renewcommand{\L}{\ifmmode\mathrm{L}\else\TextPolishL\fi}
\DeclareMathOperator{\Lie}{\mathcal{L}}
\DeclareMathOperator{\aut}{aut}
\newcommand{\Pflag}{P_{\FC}}
\newcommand{\Tflag}{\theta_{\FC}}
\setlist[enumerate]{label=\textup{(\roman*)},ref=\textup{(\roman*)},
  leftmargin=2.55em,itemsep=2.2pt,topsep=4pt,parsep=0pt}
\date{}
\ifelsevierpreprint
  
\fi

\begin{document}
\hypersetup{
  allcolors=linkink,
  pdftitle={Completeness of Invariant Flat Torsion-Free Connections on Homogeneous Spaces},
  pdfauthor={Charif Bourzik, Othmane Dani, Mehdi Nabil, Abdelhak Abouqateb}
}

\ifelsevierpreprint
  \begin{frontmatter}
\fi
\title{Completeness of Invariant Flat Torsion-Free Connections\\on Homogeneous Spaces}

\ifelsevierpreprint
  \author[maist,ispits]{Charif Bourzik}
  \ead{bourzikcharif@gmail.com}
  \author[maist]{Othmane Dani}
  \ead{othmanedani@gmail.com}
  \author[maist]{Mehdi Nabil}
  \ead{mehdi1nabil@gmail.com}
  \author[maist]{Abdelhak Abouqateb}
  \ead{a.abouqateb@uca.ma}

  \address[maist]{MAIST Laboratory, Faculty of Sciences and Technologies,
    Cadi Ayyad University,\\
    B.P. 549 Gueliz, 40000 Marrakesh, Morocco}
  \address[ispits]{Higher Institute of Nursing and Health Techniques,
    Marrakesh, Morocco}
\else
  \author{Charif Bourzik\({}^{1,2}\), Othmane Dani\({}^{1}\),\\[2pt]
    Mehdi Nabil\({}^{1}\), and Abdelhak Abouqateb\({}^{1}\)}
  \maketitle
  \begin{center}
  \small
  \({}^{1}\) MAIST Laboratory, Faculty of Sciences and Technologies,
  Cadi Ayyad University,\\
  B.P. 549 Gueliz, 40000 Marrakesh, Morocco\\
  \({}^{2}\) Higher Institute of Nursing and Health Techniques,
  Marrakesh, Morocco\\[2pt]
  \texttt{bourzikcharif@gmail.com}, \texttt{othmanedani@gmail.com}\\
  \texttt{mehdi1nabil@gmail.com}, \texttt{a.abouqateb@uca.ma}
  \end{center}
\fi

\begin{abstract}
Let $G$ be a connected Lie group and $H$ a closed subgroup, with Lie
algebras $\g$ and $\hh$. We extend Segal's criterion for geodesic
completeness to $G$-invariant flat torsion-free connections on $G/H$.
To each initial velocity we associate a canonical endomorphism of
a quotient of the tangent space. Its nonzero real eigenvalues
determine the maximal interval of the corresponding geodesic.
We prove that the connection is complete if and only if all these
endomorphisms are nilpotent. In that case, a single linear section of
$\g\to\g/\hh$ with values in the solvable radical $\rr$ makes all
right multiplications nilpotent.
We also give a finite trace criterion. Let $\L$ denote the Nomizu
representation on $\g/\hh$. The connection is complete precisely when
$\g=\hh+\rr$ and, for every $u\in\rr$, $\tr(\L_u)$ equals a weighted
sum of the traces of $\ad_u$ on the factors of a fixed composition
series of $\rr$. The weights record the proportion of each factor
that contributes to the tangent space.
If $\Ad(H)$ acts completely reducibly
on $\g$, completeness is equivalent to $\tr(\L_u)=\tr(\ad_u)$ for
all $u\in\g$. If $\g$ is perfect, $\g=\hh+\rr$ alone characterizes
completeness.
\end{abstract}

\ifelsevierpreprint
  \end{frontmatter}
\else


\fi
\thispagestyle{empty}

\setlength{\abovedisplayskip}{6pt plus 2pt minus 2pt}
\setlength{\belowdisplayskip}{\abovedisplayskip}
\setlength{\belowdisplayshortskip}{4pt plus 2pt minus 1pt}
\hypersetup{bookmarksdepth=2}
\begingroup
  \small
  \tableofcontents
\endgroup
\clearpage

\section{Introduction and main results}\label{sec:introduction}

Let $G$ be a connected Lie group, $H$ a closed subgroup and $\nabla$
a $G$-invariant flat torsion-free connection on $M=G/H$. How far can
a geodesic with a prescribed initial velocity be continued? When is
every geodesic defined on the whole real line? We answer both
questions in terms of the Lie algebras $\g$ and $\hh$ of $G$ and $H$
and the representation determined by $\nabla$.

\smallskip
\noindent\textbf{The Lie group case.}
For $H=\{e\}$, the connection defines a product on $\g$ by
$u\bullet v=(\nabla_{u^+}v^+)_e$, where $u^+$ denotes the
left-invariant vector field with value $u$ at $e$. Write
$\L_u v=u\bullet v$ and $\rR_u v=v\bullet u$. The identities
\[
 u\bullet v-v\bullet u=[u,v],\qquad
 [\L_u,\L_v]=\L_{[u,v]}
\]
express torsion-freeness and flatness, respectively. They characterize
the compatible left-symmetric products on $\g$
\cite[Proposition~2.31]{Burde}. Segal's criterion
\cite{Segal}, in the form of \cite[Theorem~3.31]{Burde}, gives
\begin{equation}\label{eq:segal}
\begin{aligned}
 \nabla\text{ is complete}
 &\ \Longleftrightarrow\ \Id_\g+\rR_u\text{ is invertible for every }u\in\g\\
 &\ \Longleftrightarrow\ \rR_u\text{ is nilpotent for every }u\in\g\\
 &\ \Longleftrightarrow\ \tr(\L_u)=\tr(\ad_u)\text{ for every }u\in\g.
\end{aligned}
\end{equation}
The last identity says that $\tr(\rR_u)=0$, since $\ad_u=\L_u-\rR_u$.
As $\rR_{tu}=t\rR_u$, the invertibility condition is equivalent to
excluding nonzero real eigenvalues for every $\rR_u$.

\smallskip
\noindent\textbf{The role of isotropy.}
Let $q:\g\to V=\g/\hh$ be the quotient map.
Assume $n=\dim V>0$ and identify $V$ with $T_oM$ at $o=eH$ via
the differential of the projection $G\to G/H$. The Nomizu representation
$\L:\g\to\End(V)$ of $\nabla$ satisfies the cocycle identity
\begin{equation}\label{eq:cocycle}
 \L_u q(v)-\L_v q(u)=q([u,v]),\qquad u,v\in\g.
\end{equation}
For $\xi\in V$, the natural candidate for right multiplication sends
$q(u)$ to $\L_u\xi$. Changing $u$ by $w\in\hh$ changes the value
by $\L_w\xi$, the infinitesimal isotropy action on $\xi$.
We therefore keep $u$ in $\g$ and define
\[
 q_\xi:\g\longrightarrow V,\qquad q_\xi(u)=q(u)+\L_u\xi.
\]
For $H=\{e\}$ it is exactly $\Id_\g+\rR_\xi$.

\smallskip
\noindent\textbf{The interval of one geodesic.}
Let $I_\xi$ be the maximal interval of the geodesic $\gamma_\xi$
through $o$ with initial velocity $\xi$ at time $0$. Choose any
linear section $j:V\to\g$, so that $q\circ j=\Id_V$. Set
\begin{equation}\label{eq:cyclic}
 A_\xi\eta=\L_{j(\eta)}\xi,\qquad
 D_\xi=\{\L_w\xi\mid w\in\hh\},\qquad
 E_\xi=\sum_{k=0}^{n-1}A_\xi^kD_\xi.
\end{equation}
The subspace $E_\xi$ is the smallest $A_\xi$-invariant subspace
containing the isotropy directions $D_\xi$. Write $\widehat A_\xi$ for the
endomorphism induced by $A_\xi$ on $V/E_\xi$.

\begin{theorem}[Maximal geodesic interval]\label{thm:interval}
For each $\xi\in V$, both $E_\xi$ and $\widehat A_\xi$ are independent
of $j$. The maximal interval is
\begin{equation}\label{eq:time}
 I_\xi
 =\comp_0\{t\in\R\mid q_{t\xi}(\g)=V\}
 =\comp_0\{t\in\R\mid\det(\Id_{V/E_\xi}+t\widehat A_\xi)\ne0\},
\end{equation}
where $\comp_0$ denotes the connected component containing $0$.
\end{theorem}

Each nonzero real eigenvalue $\lambda$ of $\widehat A_\xi$ excludes
the time $-1/\lambda$. On each side of $0$, the first excluded time
is the endpoint of $I_\xi$. If there is none, the interval is unbounded
in that direction.

\smallskip
\noindent\textbf{Completeness of the connection.}
Example~\ref{ex:rotation} gives a complete geodesic $\gamma_\xi$
for which $\widehat A_\xi$ has eigenvalues $-1\pm i$. When \emph{every} geodesic
is complete, all the quotient operators are nilpotent. In fact, one
section suffices to obtain nilpotence on $V$ itself.
Let $\rr=\rad(\g)$ denote the solvable radical of $\g$.

\begin{theorem}[Nilpotence criterion]\label{thm:main}
The following conditions are equivalent.
\begin{enumerate}
 \item\label{m:complete} The connection $\nabla$ is geodesically complete.
 \item\label{m:real} The map $q_\xi$ is surjective for every $\xi\in V$.
 \item\label{m:realspec} For every $\xi\in V$, $\widehat A_\xi$ has no
 nonzero real eigenvalue.
 \item\label{m:quotient} For every $\xi\in V$, $\widehat A_\xi$ is nilpotent.
 \item\label{m:nil} There exists a linear map $s:V\to\rr$ with
 $q\circ s=\Id_V$ such that for every $\xi\in V$ we have
 \[
    (\rR_\xi^s)^n=0,\qquad\text{where}\quad
    \rR_\xi^s(\eta)=\L_{s(\eta)}\xi\quad(\eta\in V).
 \]
\end{enumerate}
\end{theorem}

For $H=\{e\}$ we have $E_\xi=0$ and $\widehat A_\xi=\rR_\xi$.
In general, condition~\ref{m:nil} implies $q(\rr)=V$, or equivalently
$\g=\hh+\rr$. The connected solvable radical of $G$
then acts transitively on $G/H$ (Corollary~\ref{cor:radical}).

\smallskip
\noindent\textbf{A finite trace test.}
The last equality in \eqref{eq:segal} can hold for an incomplete
connection and fail for a complete one, even on reductive homogeneous
spaces (Examples~\ref{ex:halfplane} and~\ref{ex:tilted}). The difficulty
is that $\ad_u$ need not preserve $\hh$ and hence need not act on $V$.
We count the tangent directions contributed by each factor of the
adjoint representation of $\rr$ on itself.

Choose a composition series of real $\rr$-modules
\begin{equation}\label{eq:flag}
 \FC:\quad 0=F_0\subset F_1\subset\cdots\subset F_m=\rr.
\end{equation}
Thus each $F_i$ is an ideal of $\rr$ and each $B_i=F_i/F_{i-1}$
is irreducible. For $u\in\rr$, denote by $\ad_u^i$ the map induced
by $\ad_u$ on $B_i$. Define
\[
 d_i=\dim B_i,\qquad k_i=\dim q(F_i)-\dim q(F_{i-1}).
\]
The \emph{weighted trace} associated with $\FC$ is the linear form
\begin{equation}\label{eq:weight}
 \Tflag(u)=\sum_{i=1}^m\frac{k_i}{d_i}\tr(\ad_u^i),
 \qquad u\in\rr.
\end{equation}
For instance, a two-dimensional factor that contributes one tangent
direction enters the sum with weight $1/2$.

\begin{theorem}[Weighted trace criterion]\label{thm:trace}
Fix any composition series $\FC$ as in \eqref{eq:flag}. Then $\nabla$
is complete if and only if
\begin{equation}\label{eq:main}
 \g=\hh+\rr
 \qquad\text{and}\qquad
 \tr(\L_u)=\Tflag(u)\quad\text{for every }u\in\rr.
\end{equation}
\end{theorem}

It suffices to test one series and a basis of $\rr$.
Completeness forces \eqref{eq:main} for every series.

\smallskip
\noindent\textbf{An obstruction independent of the connection.}
If $0<k_i<d_i$ for even one factor, $G/H$ admits no complete
$G$-invariant flat torsion-free connection (Corollary~\ref{prop:unit}).
As $d_i$ is either $1$ or $2$, this happens precisely for a
two-dimensional factor contributing one tangent direction.
These criteria require no reductivity assumption on $G/H$.

\smallskip
\noindent\textbf{Idea of the proofs.}
In affine coordinates, geodesics are straight lines
\cite{Baues,Goldman,GH}. In Section~\ref{sec:action} we show
that, in a parallel frame along $\gamma_\xi$, the fundamental fields
associated with a basis of $\g$ are the columns of $-q_{t\xi}$.
The geodesic continues as long as these columns span $V$.

In Section~\ref{sec:proof}, when $q(\rr)=V$, we use the integers
$k_i$ to select maximal minors of $q_\xi|_{\rr}$. Their normalized
sum of squares $\Pflag$ vanishes exactly where $q_\xi$ loses rank.
Along the affine flow generated by $u\in\rr$, $\Pflag$ scales at
the exponential rate $2(\tr(\L_u)-\Tflag(u))$. If $\Pflag$ has
no zeros, a polynomial trajectory of each flow forces this rate to
vanish. The generating fields span the tangent space near $0$, so $\Pflag$ is
constant there and hence everywhere. Each selected minor is then a
bounded polynomial, hence constant. A minor nonzero at $0$ gives
the section in Theorem~\ref{thm:main}.

\smallskip
\noindent\textbf{Applications.}
For a reductive decomposition $\g=\hh\oplus\mm$, let $\rR_v$ denote
right multiplication for the Nomizu product on $\mm$. Section~\ref{sec:red} gives
\[
 \nabla\text{ is complete}
 \quad\Longleftrightarrow\quad
 (\Id_{\mm}+\rR_v)\mm+[\hh,v]=\mm\quad\text{for all }v\in\mm.
\]
The isotropy term can supply directions missing from the image of
$\Id_{\mm}+\rR_v$. For a symmetric pair with its canonical
decomposition, completeness is equivalent to nilpotence of every
$\rR_v$ and forces the transvection algebra $[\mm,\mm]\oplus\mm$
to be nilpotent (Section~\ref{sec:sym}).

For compact $G/H$, we classify the complete $G$-invariant flat
torsion-free connections for the given action
(Section~\ref{sec:compact}). Building on Yagi's work \cite{Yagi1970},
we show that $\hh$ must be an ideal of $\g$. In that case the
connections correspond bijectively to associative nilpotent products
on $\g/\hh$ whose commutator is the Lie bracket. If $H$ has finitely
many components, such a connection exists exactly when $H$ is normal
and $G/H$ is a torus.

Under complete reducibility of the action of $\Ad(H)$ on $\g$,
Section~\ref{sec:fixed} gives
\[
 \nabla\text{ is complete}
 \quad\Longleftrightarrow\quad
 \tr(\L_u)=\tr(\ad_u)\quad\text{for all }u\in\g.
\]
Equivalently, it suffices to test geodesics with $H$-fixed initial
velocities at $o$.

If $\g$ is perfect, that is, $[\g,\g]=\g$, both sides of the trace
identity in \eqref{eq:main} vanish. Completeness is then equivalent
to $\g=\hh+\rr$ (Section~\ref{sec:perfect}). If, in addition,
$\Ad(H)$ acts completely reducibly on $\g$, every such connection
is complete and its existence forces $[\hh,\hh]$ to be a Levi
subalgebra of $\g$. We obtain the following extension of
Helmstetter's theorem \cite[Corollary~21]{Helm}.

\begin{corollary}\label{cor:helm}
Let $G$ be a connected Lie group with nonzero perfect Lie algebra
$\g$. Let $H$ be a closed subgroup with solvable Lie algebra $\hh$.
If $\Ad(H)$ acts completely reducibly on $\g$, then $G/H$ admits
no $G$-invariant flat torsion-free connection.
\end{corollary}

Example~\ref{ex:hopf} shows that the complete reducibility hypothesis is essential.

\section{The maximal interval of a geodesic}\label{sec:action}

\subsection{Invariant connections and parallel transport}
Let $p:G\to G/H$ be the projection and let $\lambda_g$ denote left
translation on $G/H$ by $g\in G$. We use the identification
\[
 \Phi_e:V\longrightarrow T_oM,\qquad \Phi_e(q(u))=T_ep(u).
\]
The isotropy representation and its differential are
\[
 \Adbar_a q(u)=q(\Ad_a u),\qquad
 \adbar_w q(u)=q([w,u]),\qquad a\in H,\ w\in\hh,\ u\in\g .
\]
Our convention for fundamental vector fields is
\begin{equation}\label{eq:field}
 u^\#_x=\left.\frac{d}{dt}\right|_{t=0}\lambda_{\exp(-tu)}(x),
 \qquad [u^\#,v^\#]=[u,v]^\# .
\end{equation}
Define the endomorphism field $\Au$ by $\Au(Y)=-\nabla_Yu^\#$.
At $o$ we have
\begin{equation}\label{eq:initial}
 u^\#_o=-\Phi_e(q(u)),\qquad
 \L_u=\Phi_e^{-1}\circ(\Au)_o\circ\Phi_e.
\end{equation}
Under the correspondence for invariant connections
\cite{ABB,Nomizu}, $G$-invariant flat torsion-free connections
are in bijection with Lie algebra representations
$\L:\g\to\End(V)$ satisfying \eqref{eq:cocycle} and
\begin{equation}\label{eq:equivariance}
 \L_{\Ad_a u}=\Adbar_a\circ\L_u\circ\Adbar_{a^{-1}},
 \qquad a\in H,\quad u\in\g .
\end{equation}
In particular, \eqref{eq:cocycle} gives $\L_w=\adbar_w$ for $w\in\hh$,
and the connection is recovered from
$(\nabla_{u^\#}v^\#)_o=\Phi_e(\L_v q(u))$ by $G$-invariance.
Equivariance is required on every component of $H$.

When $H=\{e\}$, $-u^\#$ is the right-invariant field with value
$u$ at $e$. It commutes with $v^+$, so torsion-freeness gives
\[
 \L_u v=-(\nabla_{v^+}u^\#)_e
       =-(\nabla_{u^\#}v^+)_e=(\nabla_{u^+}v^+)_e=u\bullet v.
\]
This verifies the sign convention used in \eqref{eq:segal}.

For $\xi\in V$, let $\gamma_\xi:I_\xi\to M$ be the maximal geodesic
with $\gamma_\xi(0)=o$ and $\dot\gamma_\xi(0)=\Phi_e(\xi)$.
Let $\tau_t$ denote parallel transport along $\gamma_\xi$ from
$0$ to $t$, and put $P_t=\tau_t\circ\Phi_e$. Thus
$P_t\xi=\dot\gamma_\xi(t)$.

\begin{proposition}\label{prop:rank}
For $u\in\g$ and $t\in I_\xi$,
\begin{equation}\label{eq:transport}
 P_t^{-1}\bigl(u^\#_{\gamma_\xi(t)}\bigr)=-q_{t\xi}(u).
\end{equation}
If $\gamma_\xi(t)=gH$, then $\ker q_{t\xi}=\Ad_g\hh$. Moreover,
\[
 I_\xi=\comp_0\{t\in\R\mid q_{t\xi}(\g)=V\}.
\]
\end{proposition}

\begin{proof}
Since the flow of $u^\#$ preserves $\nabla$, the field $u^\#$ is
affine. In local affine coordinates its components are affine
functions, so $\nabla\Au=0$ \cite{Baues,Yagi1970}.
Consequently $(\Au)_{\gamma_\xi(t)}\circ P_t=P_t\circ\L_u$.
Differentiating in the parallel frame gives
\[
 \frac{d}{dt}\bigl(P_t^{-1}u^\#_{\gamma_\xi(t)}\bigr)
 =P_t^{-1}\nabla_{\dot\gamma_\xi(t)}u^\#=-\L_u\xi.
\]
Integration using \eqref{eq:initial} proves \eqref{eq:transport}.
The fundamental fields span each tangent space, and those vanishing
at $gH$ correspond to the Lie algebra of $gHg^{-1}$. This proves
the kernel formula and the inclusion
$I_\xi\subseteq J_\xi:=\comp_0\{t\in\R\mid q_{t\xi}(\g)=V\}$.

For the converse, we construct a smooth curve on $J_\xi$ that
agrees with $\gamma_\xi$ on $I_\xi$. Fix inner products on $\g$
and $V$, and let $q_{t\xi}^{\top}$ denote the adjoint. Surjectivity
on $J_\xi$ gives a smooth choice of $u(t)\in\g$ with
\begin{equation}\label{eq:lift-curve}
 u(t)=q_{t\xi}^{\top}(q_{t\xi}q_{t\xi}^{\top})^{-1}\xi,
 \qquad q_{t\xi}(u(t))=\xi.
\end{equation}
By \eqref{eq:transport}, $\dot\gamma_\xi(t)=-u(t)^\#_{\gamma_\xi(t)}$
on $I_\xi$. Write $r_a$ for right translation by $a$ on $G$.
The time-dependent right-invariant equation
\[
 \dot a(t)=T_e r_{a(t)}(u(t)),\qquad a(0)=e,
\]
has a unique solution on all of $J_\xi$ \cite[Section~5]{KrieglMichor}.
Its projection $c=p\circ a$ satisfies
\[
 \dot c(t)=\left.\frac{d}{ds}\right|_{s=0}
 p\bigl(\exp(su(t))a(t)\bigr)=-u(t)^\#_{c(t)},\qquad c(0)=o.
\]
By uniqueness, $c=\gamma_\xi$ on $I_\xi$.

If $I_\xi$ were a proper subinterval of $J_\xi$, it would have
a finite endpoint $b$ in $J_\xi$. As $t$ tends to $b$ within
$I_\xi$, the position and velocity of $\gamma_\xi$ converge to
$(c(b),\dot c(b))$ in $TM$. The continuation theorem for the
geodesic spray would extend $\gamma_\xi$ across $b$, contradicting
maximality. Hence $I_\xi=J_\xi$.
\end{proof}

\subsection{The quotient endomorphism}

For a fixed $\xi\in V$, a change of section modifies $A_\xi$ by
a map with image in $D_\xi$. The following lemma shows why passing
to $V/E_\xi$ preserves exactly the information needed for the
rank test.

\begin{lemma}\label{lem:eliminate}
The space $E_\xi$ in \eqref{eq:cyclic} is the smallest $A_\xi$-invariant
subspace containing $D_\xi$. Both $E_\xi$ and $\widehat A_\xi$ are
independent of the section $j$. For every $t\in\R$,
\[
 q_{t\xi}(\g)=V
 \quad\Longleftrightarrow\quad
 \det(\Id_{V/E_\xi}+t\widehat A_\xi)\ne0.
\]
\end{lemma}

\begin{proof}
Cayley--Hamilton gives $A_\xi^n D_\xi\subseteq E_\xi$, so $E_\xi$
is invariant. Minimality follows because any invariant subspace
containing $D_\xi$ contains every $A_\xi^kD_\xi$.
If $j'$ is another section, then $(j'-j)(V)\subseteq\hh$. Thus
$(A'_\xi-A_\xi)(V)\subseteq D_\xi$. On subspaces containing $D_\xi$,
invariance under $A_\xi$ is equivalent to invariance under $A'_\xi$.
The two minimal subspaces coincide, and the induced maps agree on
their common quotient.

The rank assertion is immediate at $t=0$. For $t\ne0$, the
decomposition $\g=j(V)\oplus\hh$ gives
\[
 U_t:=q_{t\xi}(\g)=(\Id_V+tA_\xi)V+D_\xi.
\]
For $\eta\in U_t$, the vector
$tA_\xi\eta=(\Id_V+tA_\xi)\eta-\eta$ belongs to $U_t$.
Hence $E_\xi\subseteq U_t$ by minimality. Passing to the quotient,
we obtain
\[
 U_t/E_\xi=(\Id_{V/E_\xi}+t\widehat A_\xi)(V/E_\xi).
\]
The left-hand side is $V/E_\xi$ exactly when $U_t=V$, proving
the assertion.
\end{proof}

\begin{proof}[Proof of Theorem~\ref{thm:interval}]
Proposition~\ref{prop:rank} gives the first equality in
\eqref{eq:time}, and Lemma~\ref{lem:eliminate} gives the second.
For $t\ne0$ the determinant vanishes precisely when $-1/t$ is an
eigenvalue of $\widehat A_\xi$.
\end{proof}

\subsection{Transitivity of the radical}

The kernel formula in Proposition~\ref{prop:rank} converts a fixed
point of the affine action of a Levi subalgebra into a restriction
on the isotropy algebra.

\begin{corollary}\label{cor:radical}
If $\nabla$ is complete, then $\g=\hh+\rr$, or equivalently
$q(\rr)=V$. This equality holds exactly when the connected
solvable radical of $G$ acts transitively on $G/H$.
\end{corollary}

\begin{proof}
Choose a Levi decomposition $\g=\s\ltimes\rr$. Whitehead's first
lemma applied to the cocycle $q|_{\s}$ gives $\xi\in V$ with
$q(u)=\L_u\xi$ for $u\in\s$. Thus $\s\subseteq\ker q_{-\xi}$.
Completeness allows us to write $\gamma_{-\xi}(1)=gH$ for some
$g\in G$. By Proposition~\ref{prop:rank}, $\s\subseteq\Ad_g\hh$.
Since $\rr$ is $\Ad(G)$-invariant,
\[
 \g=\Ad_{g^{-1}}\s+\rr\subseteq\hh+\rr.
\]

Let $R$ be the connected solvable radical of $G$. Its orbit through
$o$ has tangent space $\Phi_e(q(\rr))$. Hence $q(\rr)=V$ exactly
when this orbit is open. Normality of $R$ gives
$R\cdot(gH)=\lambda_g(R\cdot o)$, so in that case every $R$-orbit
is open. Connectedness of $G/H$ gives transitivity.
\end{proof}

\section{Completeness, nilpotence and weighted traces}\label{sec:proof}

For a Lie group, $\det(\Id_\g+\rR_\xi)$ vanishes precisely
where $q_\xi$ loses rank. On $G/H$ the matrix of
$q_\xi$ is generally rectangular. We construct a polynomial with
the same role by selecting minors along a composition series.
The argument works for any solvable ideal $\mathfrak l$ of $\g$
with $q(\mathfrak l)=V$. This flexibility will be useful for
symmetric spaces.

\subsection{Ranks along ideals}

For $u\in\g$, let $\varphi_t^u$ be the flow on $V$ of the affine
vector field $X_u(\eta)=q_\eta(u)$. By \eqref{eq:cocycle} and
$[\L_u,\L_v]=\L_{[u,v]}$,
\[
 \L_u q_\eta(v)-\L_v q_\eta(u)=q_\eta([u,v]).
\]
Thus $Q(t)=q_{\varphi_t^u(\eta)}$ satisfies
$Q'(t)v=\L_v Q(t)u=\L_u Q(t)v-Q(t)[u,v]$. Solving this linear
equation yields
\begin{equation}\label{eq:orbit-equiv}
 q_{\varphi_t^u(\eta)}=e^{t\L_u}\circ q_\eta\circ e^{-t\ad_u}.
\end{equation}

\begin{lemma}\label{lem:flag}
Let $\mathfrak l$ be an ideal of $\g$ with $q(\mathfrak l)=V$,
and let $F$ be an ideal of $\mathfrak l$. Then
$\dim q_\xi(F)\leq\dim q(F)$ for all $\xi\in V$. If
$q_\xi(\g)=V$, then $q_\xi(\mathfrak l)=V$ and
$\dim q_\xi(F)=\dim q(F)$.
\end{lemma}

\begin{proof}
Take a subalgebra $\mathfrak b\subseteq\g$ and an ideal $\aaa$
of $\mathfrak b$. We claim that
\[
 q_\xi(\mathfrak b)=V
 \quad\Longrightarrow\quad
 \dim q_\xi(\aaa)=\max_{\eta\in V}\dim q_\eta(\aaa).
\]
Indeed, the map $\Psi:\mathfrak b\to V$, $u\mapsto\varphi_1^u(\xi)$,
has differential $q_\xi|_{\mathfrak b}$ at $0$, since
$\Psi(tu)=\varphi_t^u(\xi)$. Its image therefore contains a
neighborhood of $\xi$. By \eqref{eq:orbit-equiv} and
$e^{-t\ad_u}\aaa=\aaa$ for $u\in\mathfrak b$, the rank of
$q_\eta|_{\aaa}$ is constant there. Every minor of larger order
vanishes on this neighborhood and hence, by polynomiality, on $V$.

Apply the claim to $(\mathfrak b,\aaa)=(\mathfrak l,F)$ at $0$.
This gives the inequality. If $q_\xi(\g)=V$, applying it to
$(\g,\mathfrak l)$ at $\xi$ gives $q_\xi(\mathfrak l)=V$, since
the maximum rank is attained at $0$. Applying it once more to
$(\mathfrak l,F)$ at $\xi$ gives equality.
\end{proof}

\subsection{A polynomial constructed from maximal minors}

Fix a solvable ideal $\mathfrak l$ with $q(\mathfrak l)=V$ and
a composition series $\FC$ of its adjoint representation,
\[
 0=F_0\subset F_1\subset\cdots\subset F_m=\mathfrak l.
\]
We use $B_i,d_i,k_i,\ad_u^i$ and $\Tflag$ as in
\eqref{eq:flag}--\eqref{eq:weight}, with $\mathfrak l$ in place of
$\rr$. Thus $0\leq k_i\leq d_i$, $\sum_i k_i=n$, and
\[
 a_i(u)=\frac{1}{d_i}\tr(\ad_u^i),\qquad
 \Tflag(u)=\sum_i k_i a_i(u),\qquad u\in\mathfrak l.
\]

\begin{lemma}\label{lem:irreducible}
Each $B_i$ has dimension one or two. In dimension one,
$\ad_u^i=a_i(u)\Id_{B_i}$. In dimension two there is a real basis
of $B_i$ and a nonzero linear form $b_i\in\mathfrak l^*$ such that
\begin{equation}\label{eq:rotation}
 \ad_u^i=
 \begin{pmatrix}a_i(u)&-b_i(u)\\ b_i(u)&a_i(u)\end{pmatrix}
 \qquad (u\in\mathfrak l).
\end{equation}
In either case the induced endomorphisms commute.
\end{lemma}

\begin{proof}
By Lie's theorem, the complexified representation has a common
eigenvector $x+iy$ with eigenvalue $\alpha(u)+i\beta(u)$ for
$u\in\mathfrak l$. The real span of $x,y$ is a nonzero invariant
subspace, hence all of $B_i$. If $x,y$ are independent, the matrix
in the basis $(x,-y)$ has the form \eqref{eq:rotation} with
$a_i=\alpha$ by the trace formula and $b_i=\beta$. If $\beta$
were zero, every real line would be invariant. The one-dimensional
case is immediate.
\end{proof}

For each $i$, choose representatives $e_{i,1},\ldots,e_{i,d_i}$
in $F_i$ of a basis as in Lemma~\ref{lem:irreducible}. Let
$\mathcal I$ consist of the ordered families $I=(v_1,\ldots,v_n)$
obtained by choosing $k_i$ representatives at each step, in the
original order. Fix a basis $\mathcal B$ of $V$ and put
\begin{equation}\label{eq:minors}
 M_I(\xi)=\det_{\mathcal B}\bigl(q_\xi(v_1),\ldots,q_\xi(v_n)\bigr).
\end{equation}

\begin{lemma}\label{prop:minors}
The formula
\[
 \Pflag(\xi)=
 \frac{\displaystyle\sum_{I\in\mathcal I}M_I(\xi)^2}
      {\displaystyle\sum_{I\in\mathcal I}M_I(0)^2}
\]
defines a nonnegative polynomial of degree at most $2n$ with
$\Pflag(0)=1$. Moreover,
\begin{equation}\label{eq:one-minor}
 q_\xi(\g)=V
 \quad\Longleftrightarrow\quad
 M_I(\xi)\ne0\text{ for some }I\in\mathcal I
 \quad\Longleftrightarrow\quad \Pflag(\xi)>0 .
\end{equation}
\end{lemma}

\begin{proof}
If $q_\xi(\g)=V$, Lemma~\ref{lem:flag} gives
$q_\xi(\mathfrak l)=V$ and
$\dim(q_\xi(F_i)/q_\xi(F_{i-1}))=k_i$. At step $i$ we can thus
select $k_i$ of the vectors $q_\xi(e_{i,j})$ whose classes form
a basis of this quotient. The resulting family is a basis of $V$.
Conversely, a nonzero minor gives surjectivity. Applying this at
$\xi=0$ shows that the denominator is positive. Each column is
affine in $\xi$, so each minor has degree at most $n$.
\end{proof}

\subsection{The weighted trace and the affine flow}

\begin{lemma}\label{lem:scaling}
For $u\in\mathfrak l$, $\xi\in V$ and $t\in\R$,
\begin{align}
 \Pflag(\varphi_t^u(\xi))
 &=e^{2t(\tr(\L_u)-\Tflag(u))}\Pflag(\xi),\label{eq:trace-flow}\\
 (d\Pflag)_\xi(q_\xi(u))
 &=2\bigl(\tr(\L_u)-\Tflag(u)\bigr)\Pflag(\xi).
 \label{eq:derivative}
\end{align}
In particular, $\Pflag$ depends only on $\FC$, $q$ and $\L$.
\end{lemma}

\begin{proof}
By \eqref{eq:orbit-equiv}, for $I=(v_1,\ldots,v_n)$ we have
\[
 M_I(\varphi_t^u(\xi))
 =e^{t\tr(\L_u)}
 \det_{\mathcal B}\bigl(q_\xi(e^{-t\ad_u}v_1),\ldots,
                        q_\xi(e^{-t\ad_u}v_n)\bigr).
\]
Only the induced action on each $B_i$ matters in the determinant.
Indeed, there are $r=\sum_{j<i}k_j$ preceding columns from the
earlier factors, all in $q_\xi(F_{i-1})$. This space has dimension
at most $r$ by Lemma~\ref{lem:flag}. Any additional column in it
makes the determinant zero. Multilinearity therefore allows us to
discard all terms from $F_{i-1}$ in the columns selected at step $i$.

If $k_i=0$ there is no contribution. If $k_i=d_i$, the determinant
acquires the factor
$\det(e^{-t\ad_u^i})=e^{-tk_i a_i(u)}$.
The remaining case is $k_i=1$, $d_i=2$. By \eqref{eq:rotation},
$e^{-t\ad_u^i}$ is a rotation multiplied by $e^{-ta_i(u)}$.
For each fixed choice of the other columns, the two corresponding
minors therefore transform as a pair whose sum of squares is
multiplied by $e^{-2ta_i(u)}$. Applying this argument successively
to every factor gives the total multiplier
\[
 e^{2t\tr(\L_u)}\prod_i e^{-2tk_i a_i(u)}
 =e^{2t(\tr(\L_u)-\Tflag(u))}.
\]
This proves \eqref{eq:trace-flow}. Differentiation at $t=0$ gives
\eqref{eq:derivative}.

Finally, \eqref{eq:trace-flow} at $\xi=0$ fixes the value of
$\Pflag$ at every $\varphi_1^u(0)$ with $u\in\mathfrak l$.
These points fill a neighborhood of $0$, since the differential of
$u\mapsto\varphi_1^u(0)$ at $u=0$ is $q|_{\mathfrak l}$.
Polynomiality gives independence of all auxiliary choices on $V$.
\end{proof}

The next observation explains why a nonvanishing polynomial with
the transformation law \eqref{eq:trace-flow} must have zero
exponential rate.

\begin{lemma}\label{lem:flow}
	Let $f$ be a polynomial on a finite-dimensional real vector space
	$W$ such that $f(\eta)\ne0$ for all $\eta\in W$. If $A\in\End(W)$,
	$b\in W$ and $c\in\R$ satisfy
	\[
	(df)_\eta(A\eta+b)=cf(\eta),\qquad \forall\eta\in W,
	\]
	then $c=0$.
\end{lemma}

\begin{proof}
	Put $r=\dim W$. By the Fitting decomposition, write
	$b=b_0+b_1$ with $b_0\in\ker A^r$ and $b_1\in\im A^r$.
	Since $A$ is invertible on $\im A^r$, choose $\eta_1$ there
	such that $A\eta_1=-b_1$. The polynomial curve
	\[
	\eta(t)=\eta_1+\sum_{j=0}^{r-1}\frac{t^{j+1}}{(j+1)!}A^j b_0
	\]
	satisfies $\dot\eta(t)=A\eta(t)+b$. Thus $p(t)=f(\eta(t))$
	is a nonzero polynomial satisfying $p'=cp$. Comparing degrees
	gives $c=0$.
\end{proof}

\begin{proposition}[Trace criterion for a transitive solvable ideal]\label{thm:det}
Let $\mathfrak l$ be a solvable ideal of $\g$ with
$q(\mathfrak l)=V$, and let $\FC$ be any composition series of
its adjoint representation. Then
\begin{equation}\label{eq:interval}
 I_\xi=\comp_0\{t\in\R\mid\Pflag(t\xi)>0\},\qquad \xi\in V.
\end{equation}
The following conditions are equivalent.
\begin{enumerate}
 \item The connection $\nabla$ is complete.
 \item $\tr(\L_u)=\Tflag(u)$ for every $u\in\mathfrak l$.
 \item $(d\Pflag)_0=0$.
 \item $\Pflag$ is identically $1$ on $V$.
 \item Every selected minor $M_I$ is constant on $V$.
\end{enumerate}
\end{proposition}

\begin{proof}
The interval formula follows from \eqref{eq:time} and
\eqref{eq:one-minor}. By transitivity, completeness is equivalent
to $\Pflag>0$ on $V$. When this holds, apply Lemma~\ref{lem:flow}
to \eqref{eq:derivative} for each $u\in\mathfrak l$, with
$A=\L_u$ and $b=q(u)$. We obtain
$\tr(\L_u)-\Tflag(u)=0$. This proves $\mathrm{(i)}\Rightarrow\mathrm{(ii)}$.

Evaluating \eqref{eq:derivative} at $0$ gives
\[
 (d\Pflag)_0(q(u))=2\bigl(\tr(\L_u)-\Tflag(u)\bigr).
\]
Since $q(\mathfrak l)=V$, conditions \textup{(ii)} and \textup{(iii)}
are equivalent. Under \textup{(ii)}, \eqref{eq:derivative} implies
that $(d\Pflag)_\xi$ vanishes on $q_\xi(\mathfrak l)$. This image
equals $V$ near $0$ by openness of surjectivity. Hence $\Pflag=1$
on a ball about $0$, and therefore everywhere.

If $\Pflag=1$, each $M_I$ is a bounded polynomial on $V$ and thus
constant. Conversely, constant minors give $\Pflag=1$, which implies
completeness by \eqref{eq:interval}.
\end{proof}

\begin{proof}[Proof of Theorem~\ref{thm:trace}]
Completeness implies $q(\rr)=V$ by Corollary~\ref{cor:radical}.
Once $q(\rr)=V$, Proposition~\ref{thm:det} applied to
$\mathfrak l=\rr$ gives both directions of the trace criterion.
\end{proof}

\subsection{A single section for all velocities}

A linear section $s:V\to\mathfrak l$ of $q|_{\mathfrak l}$ is
\emph{adapted} to $\FC$ if $s(q(F_i))\subseteq F_i$ for every $i$.
For any linear section set
\[
 \rR_\xi^s\eta=\L_{s(\eta)}\xi,\qquad
 D_s(\xi)=\det(q_\xi\circ s)=\det(\Id_V+\rR_\xi^s).
\]
If $I=(v_1,\ldots,v_n)\in\mathcal I$ satisfies $M_I(0)\ne0$,
the rule $s(q(v_j))=v_j$ defines an adapted section. Indeed, the
first $\dim q(F_i)$ images form a basis of $q(F_i)$.
Computing in the basis $(q(v_1),\ldots,q(v_n))$ gives
\begin{equation}\label{eq:minor-section}
 D_s(\xi)=M_I(\xi)/M_I(0).
\end{equation}

\begin{proof}[Proof of Theorem~\ref{thm:main}]
Transitivity lets us test completeness at $o$. The interval
formula \eqref{eq:time} gives the equivalence of
\ref{m:complete}, \ref{m:real} and \ref{m:realspec} by allowing
$t$ and $\xi$ to vary.

Suppose $\nabla$ is complete. Then $q(\rr)=V$. Take a composition
series of $\rr$ and choose $I$ with $M_I(0)\ne0$.
Proposition~\ref{thm:det} and \eqref{eq:minor-section} give
$D_s=1$ for the corresponding section. For $\lambda\ne0$,
\[
 \det(\lambda\Id_V-\rR_\xi^s)
 =\lambda^n D_s(-\xi/\lambda)=\lambda^n.
\]
This is a polynomial identity in $\lambda$. Cayley--Hamilton
therefore gives $(\rR_\xi^s)^n=0$ for every $\xi$, with the same
section $s$. This proves \ref{m:nil}.

Under \ref{m:nil}, take $j=s$ in \eqref{eq:cyclic}. Then
$A_\xi=\rR_\xi^s$ is nilpotent, and so is its quotient
$\widehat A_\xi$. This proves \ref{m:quotient}, which implies
\ref{m:realspec}.
\end{proof}

We next identify the trace of right multiplication for a particular
adapted section and determine what completeness forces for every
adapted section.

\begin{lemma}\label{prop:derivative}
There is an adapted section $s_0:V\to\mathfrak l$ such that
\begin{equation}\label{eq:traces-at-zero}
 \tr(\rR^{s_0}_{q(u)})=\tr(\L_u)-\Tflag(u),
 \qquad u\in\mathfrak l.
\end{equation}
\end{lemma}

\begin{proof}
Consider the surjection
\[
 \pi_i:B_i\longrightarrow q(F_i)/q(F_{i-1}),\qquad
 v+F_{i-1}\longmapsto q(v)+q(F_{i-1}).
\]
Choose the bases of Lemma~\ref{lem:irreducible} so that the last
$d_i-k_i$ vectors span $\ker\pi_i$. The only nontrivial adjustment
is a rotation when $d_i=2$ and $k_i=1$, which preserves
\eqref{eq:rotation}. By Lemma~\ref{lem:scaling} this does not
change $\Pflag$.

Selecting the first $k_i$ representatives at each step gives a
family $I_0$ with $M_{I_0}(0)\ne0$. Every other selection gives
a column in the span of the earlier factors at $0$, so
$M_I(0)=0$ for $I\ne I_0$. Let $s_0$ be the section corresponding
to $I_0$. By \eqref{eq:minor-section},
\[
 \Pflag(\xi)=D_{s_0}(\xi)^2+
       \sum_{I\ne I_0}\frac{M_I(\xi)^2}{M_{I_0}(0)^2}.
\]
Only the first term contributes to the derivative at $0$. Hence
\[
 (d\Pflag)_0(\eta)
 =2\left.\frac{d}{dt}\right|_{t=0}\det(\Id_V+t\rR_\eta^{s_0})
 =2\tr(\rR_\eta^{s_0}).
\]
Set $\eta=q(u)$ and use \eqref{eq:derivative} at $0$.
\end{proof}

\begin{corollary}[An obstruction to completeness]\label{prop:unit}
If $\nabla$ is complete, then $k_i\in\{0,d_i\}$ for every $i$,
and $D_s=1$ for every adapted section $s$. In particular, if
$0<k_i<d_i$ for one factor, $G/H$ admits no complete
$G$-invariant flat torsion-free connection.
\end{corollary}

\begin{proof}
Use the bases and the family $I_0$ of Lemma~\ref{prop:derivative}.
By Proposition~\ref{thm:det}, $M_{I_0}$ is a nonzero constant.
Suppose $k_i=1$ and $d_i=2$. Choose $u\in\mathfrak l$ such that
$b_i(u)\ne0$ and set $t=\pi/(2b_i(u))$. By \eqref{eq:rotation},
\[
 e^{-t\ad_u}e_{i,1}\equiv-e^{-ta_i(u)}e_{i,2}\pmod{F_{i-1}}.
\]
Thus $q(e^{-t\ad_u}e_{i,1})\in q(F_{i-1})$.
The preceding $\dim q(F_{i-1})$ columns of the transformed
family also lie in this space. By \eqref{eq:orbit-equiv},
$M_{I_0}(\varphi_t^u(0))=0$, a contradiction. This excludes the
only possible intermediate value of $k_i$. The obstruction depends
only on $\g,\hh$ and the chosen series.

There is now only one selected family. If its vector $v_j$ comes
from $F_i$, then $k_i=d_i$ and $\pi_i$ is injective. Adaptedness
gives
\[
 s(q(v_j))-v_j\in F_i\cap\hh\subseteq F_{i-1}.
\]
We may thus replace $v_j$ by $s(q(v_j))$ without changing its class
in $B_i$. Lemma~\ref{lem:scaling} and \eqref{eq:minor-section} give
$D_s^2=\Pflag=1$. Since $D_s(0)=1$ and $V$ is connected, $D_s=1$.
\end{proof}

\Needspace{10\baselineskip}
\begin{corollary}[Trace and determinant tests for sections]\label{cor:adapted}
	Suppose $q(\rr)=V$. Fix a composition series $\FC$ of $\rr$
	and the section $s_0$ constructed in Lemma~\ref{prop:derivative}.
	The following assertions are equivalent.
	\begin{enumerate}
		\item $\nabla$ is complete.
		\item $\tr(\rR_\xi^{s_0})=0$ for all $\xi\in V$.
		\item $\tr(\rR_\xi^s)=0$ for all $\xi\in V$ and every adapted section $s$.
		\item $D_s=1$ for some linear section $s:V\to\rr$ of $q|_\rr$.
		\item For some linear section $s:V\to\rr$ of $q|_\rr$,
		$\rR_\xi^s$ has no nonzero real eigenvalue for any $\xi\in V$.
	\end{enumerate}
\end{corollary}

\begin{proof}
	By \eqref{eq:traces-at-zero} and Theorem~\ref{thm:trace},
	$\mathrm{(i)}\Leftrightarrow \mathrm{(ii)}$. By Corollary~\ref{prop:unit},
	completeness gives $D_s=1$ for every adapted section $s$.
	Differentiating $D_s(t\xi)$ at $t=0$ yields
	$\tr(\rR_\xi^s)=0$. Thus $\mathrm{(i)}\Rightarrow \mathrm{(iii)}\Rightarrow \mathrm{(ii)}$ and
	$\mathrm{(i)}\Rightarrow \mathrm{(iv)}$. Since $D_s(t\xi)=\det(\Id_V+t\rR_\xi^s)$,
	$\mathrm{(iv)}\Rightarrow \mathrm{(v)}$. Finally, $\mathrm{(v)}$ makes $q_\xi\circ s$ invertible
	for all $\xi$, so $q_\xi$ is onto. This proves $\mathrm{(i)}$.
\end{proof}

Different series can give different polynomials. The trace
identity determines when they coincide.

\begin{corollary}[Change of composition series]\label{cor:equalflags}
	For two composition series $\FC$ and $\FC'$ of the same solvable
	ideal $\mathfrak l$ with $q(\mathfrak l)=V$,
	\[
	P_{\FC}=P_{\FC'}
	\quad\Longleftrightarrow\quad
	\theta_{\FC}=\theta_{\FC'}\quad\text{on }\mathfrak l .
	\]
	If the two linear forms differ, $G/H$ admits no complete
	$G$-invariant flat torsion-free connection.
\end{corollary}

\begin{proof}
	Evaluate \eqref{eq:derivative} at $0$ for the forward implication.
	Conversely, if the two linear forms agree, \eqref{eq:derivative}
	shows that the differential of $P_{\FC}/P_{\FC'}$ vanishes on
	$q_\xi(\mathfrak l)=V$ near $0$. The ratio is therefore constant
	on a ball about $0$.
	Both polynomials equal $1$ at $0$, so they coincide everywhere.
	The last assertion follows from Proposition~\ref{thm:det}.
\end{proof}

The nilpotent operators in Theorem~\ref{thm:main} also yield a
polynomial choice of the lift in \eqref{eq:lift-curve}.

\begin{corollary}[Polynomial right inverse]\label{cor:polynomial}
	The connection $\nabla$ is complete if and only if there exists
	a polynomial map $Q:V\to\Hom(V,\rr)$ of degree at most $n-1$
	such that $q_\xi\circ Q(\xi)=\Id_V$ for every $\xi\in V$.
\end{corollary}

\begin{proof}
	Such a map makes every $q_\xi$ surjective. Conversely, suppose
	$\nabla$ is complete. Choose $s$ as in assertion $\mathrm{(v)}$ of
	Theorem~\ref{thm:main}. Since $(\rR_\xi^s)^n=0$, the finite
	geometric sum gives
	\[
		Q(\xi)=s\circ\sum_{j=0}^{n-1}(-\rR_\xi^s)^j,\qquad
		q_\xi\circ Q(\xi)
		=(\Id_V+\rR_\xi^s)\sum_{j=0}^{n-1}(-\rR_\xi^s)^j=\Id_V.
	\]
	The degree bound follows from the linearity of $\xi\mapsto\rR_\xi^s$.
\end{proof}

\subsection{Examples}
The following examples illustrate the role of the sum of squares
and the weights in the trace formula. In both cases $G/H$ is
an open orbit in $\R^3$ with the standard flat connection.
For an infinitesimal affine transformation $u=(A,b)$, we have
$u^\#_p=-(Ap+b)$. Thus, under the identification $V=T_o(G/H)=\R^3$,
\[
q(u)=Ao+b,\qquad \L_u=A,\qquad q_\xi(u)=A(o+\xi)+b.
\]

\begin{example}[A vanishing minor along a complete geodesic]\label{ex:rotation}
	Let $G$ be the group of linear transformations of $\R^2\times\R$
	given by
	\[
	(\eta,z)\longmapsto(aR\eta,z+\ell(\eta)),\qquad
	a>0,\quad R\in\SO_2(\R),\quad \ell\in\Hom(\R^2,\R).
	\]
	The orbit of $o=e_1$ is $(\R^2\setminus\{0\})\times\R$.
	Let $E_{ij}$ denote
	the matrix units and put
	\[
	X=\operatorname{diag}(1,1,0),\quad Y=E_{21}-E_{12},
	\quad T_1=E_{31},\quad T_2=E_{32}.
	\]
	Then $\g=\Vect(T_1,T_2,X,Y)$ and $\hh=\R T_2$.
	The plane $F_1=\Vect(T_1,T_2)$ is an ideal on which $\ad_Y$
	acts by a quarter turn. Hence
	\[
	0\subset F_1\subset F_1+\R X\subset\g
	\]
	is a composition series with $d_1=2$ and $k_1=1$.
	We therefore select one of the two columns corresponding
	to $T_1,T_2$, together with those corresponding to $X,Y$.

	For $\xi=(x,y,z)$, put $r=1+x$. In the basis $(T_1,T_2,X,Y)$
	of $\g$ and the standard basis of $V=\R^3$,
	\[
	q_\xi=
	\begin{pmatrix}
		0&0&r&-y\\
		0&0&y&r\\
		r&y&0&0
	\end{pmatrix}.
	\]
	Thus the two selected minors and their sum of squares are
	\[
	M_1(\xi)=r(r^2+y^2),\qquad M_2(\xi)=y(r^2+y^2),\qquad
	\Pflag(\xi)=(r^2+y^2)^3 .
	\]
	Formula~\eqref{eq:interval} now gives
	\[
	\begin{aligned}
		\xi=(-1,1,0)&\ \Longrightarrow\
		\Pflag(t\xi)=\bigl((1-t)^2+t^2\bigr)^3>0,
		&& I_\xi=\R,\\
		\xi=(-1,0,0)&\ \Longrightarrow\
		\Pflag(t\xi)=(1-t)^6,
		&& I_\xi=(-\infty,1).
	\end{aligned}
	\]
	At $t=1$ the first minor vanishes in both cases. In the first
	case $M_2(\xi)=1$, so the rank remains three. In the second
	case both minors vanish and the geodesic approaches the boundary
	as $t\to1^-$.

	For $\xi=(-1,1,0)$, choose the section sending $e_1,e_2,e_3$
	to $X,Y,T_1$, respectively. Then $D_\xi=E_\xi=\R e_3$.
	In the quotient basis given by the classes of $e_1,e_2$,
	\[
	 \widehat A_\xi=
	 \begin{pmatrix}-1&-1\\1&-1\end{pmatrix},
	 \qquad
	 \det(\Id+t\widehat A_\xi)=(1-t)^2+t^2 .
	\]
	The eigenvalues are $-1\pm i$. Thus $\gamma_\xi$ is complete
	although $\widehat A_\xi$ is not nilpotent.
\end{example}

\Needspace{6\baselineskip}
\begin{example}[The weighted trace on a nonreductive homogeneous space]\label{ex:nonred}
	For $\lambda\in\R$, let $G$ be the group of affine transformations
	\[
		(x,y,z)\longmapsto
		\left(e^{\lambda t}x+\int_0^t e^{\lambda a}\,da,\
		y+bz+c,\ e^tz+d\right),\qquad t,b,c,d\in\R .
	\]
	The orbit of $0$ is
	$U_\lambda=\{(x,y,z)\in\R^3\mid1+\lambda x>0\}$.
	In particular, $U_0=\R^3$. Put
	\[
	X=(\operatorname{diag}(\lambda,0,1),e_1),\quad
	Y=(0,e_2),\quad Z=(0,e_3),\quad T=(E_{23},0).
	\]
	We have $\hh=\R T$, and the nonzero brackets, up to
	skew-symmetry, are
	\begin{equation}\label{eq:nonred-brackets}
		[X,T]=-T,\qquad [X,Z]=Z,\qquad [T,Z]=Y .
	\end{equation}
	An $\Ad(H)$-invariant complement of $\hh$ would contain
	$X+aT$ for some $a\in\R$ and hence $[T,X+aT]=T$, a
	contradiction.

	The successive spans of $(Y,T,Z,X)$ form a composition series.
	All factors have dimension one. The corresponding values of
	$k_i$ are $1,0,1,1$, since $q(T)=0$. Thus only the term
	corresponding to $T$ is omitted in the weighted trace.
	By \eqref{eq:nonred-brackets},
	\[
	\tr(\ad_X)=0-1+1+0=0,\qquad
	\Tflag(X)=0+1+0=1,\qquad
	\tr(\L_X)=1+\lambda.
	\]
	All three forms vanish on $Y,Z,T$. Since $\g$ is solvable,
	$\rr=\g$. Theorem~\ref{thm:trace} gives
	\[
	\nabla\text{ is complete}
	\quad\Longleftrightarrow\quad \lambda=0 .
	\]
	The unweighted identity $\tr(\L_u)=\tr(\ad_u)$ holds for every $u\in\g$
	precisely when $\lambda=-1$.

	We can also read off the maximal interval directly.
	For $\xi=(x,y,z)$ the selected columns in the order $(X,Y,Z)$
	give
	\[
	\begin{pmatrix}
		1+\lambda x&0&0\\
		0&1&0\\
		z&0&1
	\end{pmatrix},
	\qquad \Pflag(\xi)=(1+\lambda x)^2,\qquad
	I_\xi=\{t\in\R\mid 1+\lambda tx>0\}.
	\]
	For instance, if $\lambda=-1$, the geodesic with initial
	velocity $e_1$ approaches the plane $x=1$ as $t\to 1^-$.
\end{example}

\section{Reductive homogeneous spaces}\label{sec:red}

\subsection{Right multiplication and the isotropy orbit}

A homogeneous space $G/H$ is called \emph{reductive} if there
exists a decomposition
\[
\g=\hh\oplus\mm,\qquad
\Ad_a(\mm)=\mm,\qquad \forall a\in H.
\]
Fix such a decomposition and write $u=u_{\hh}+u_{\mm}$ for
$u\in\g$. We identify $V=\g/\hh$ with $\mm$ via $q|_{\mm}$.
For $v\in\mm$, we write $q_v$ and $I_v$ for $q_{q(v)}$ and
$I_{q(v)}$, respectively.

Recall that the $G$-invariant flat torsion-free connections
on $G/H$ are in one-to-one correspondence with the
$H$-equivariant bilinear products
$\bb:\mm\times\mm\to\mm$ satisfying
\begin{equation}\label{eq:nomizu-reductive}
	\begin{aligned}
		\bb(u,v)-\bb(v,u)&=[u,v]_{\mm},\\
		[\bb_u,\bb_v]&=\bb_{[u,v]_{\mm}}
		+\ad_{[u,v]_{\hh}}|_{\mm},
	\end{aligned}
	\qquad \forall u,v\in\mm,
\end{equation}
where $\bb_u(v)=\bb(u,v)$
(see \cite{Nomizu} and \cite[Corollary~4.4]{ABB}).
Here $H$-equivariance means that
\[
\bb(\Ad_a u,\Ad_a v)=\Ad_a\bb(u,v),
\qquad \forall a\in H,\quad \forall u,v\in\mm.
\]

Let $\nabla$ be such a connection and $\bb$ its associated
product. The Nomizu representation is given by
\[
	\L_{w+u}v=[w,v]+\bb(u,v),
	\qquad \forall w\in\hh,\quad \forall u,v\in\mm.
\]
For $v\in\mm$, set
\[
\rR_v(u)=\bb(u,v),\qquad
[\hh,v]=\{[w,v]\mid w\in\hh\}.
\]
Since $q(w+u)=u$, we obtain
\begin{equation}\label{eq:red-evaluation}
	q_v(w+u)=(\Id_{\mm}+\rR_v)u+[w,v].
\end{equation}
Thus the image of $q_v$ is the sum of the image of
$\Id_{\mm}+\rR_v$ and the tangent space $[\hh,v]$ to the
isotropy orbit through $v$.

For the section $j=(q|_{\mm})^{-1}$, we have
\begin{equation}\label{eq:red-space}
	A_v=\rR_v,\qquad D_v=[\hh,v],\qquad
	E_v=\sum_{k=0}^{n-1}\rR_v^k[\hh,v].
\end{equation}
By Lemma~\ref{lem:eliminate}, $E_v$ is the smallest
$\rR_v$-invariant subspace containing $[\hh,v]$. Denote by
$\widehat{\rR}_v$ the endomorphism induced by $\rR_v$ on
$\mm/E_v$.

We write $[\hh,v]^\circ$ for the annihilator of $[\hh,v]$
in $\mm^*$. We define the signed dual $\rR_v^*$ by
\[
\langle\rR_v^*\alpha,u\rangle
=-\langle\alpha,\rR_v u\rangle,
\qquad \forall \alpha\in\mm^*,\quad \forall u\in\mm.
\]

If $\rR_v^*\alpha=\lambda\alpha$, then
\[
\langle\alpha,\rR_v^k[w,v]\rangle
=(-\lambda)^k\langle\alpha,[w,v]\rangle,
\qquad \forall w\in\hh,\quad \forall k\geq0.
\]
Thus an eigenvector of $\rR_v^*$ vanishes on $E_v$ if and
only if it vanishes on $[\hh,v]$.

\Needspace{6\baselineskip}
\begin{corollary}[Criteria for a reductive decomposition]\label{cor:red}
	Let $\nabla$ be a $G$-invariant flat torsion-free connection
	on a reductive homogeneous space $G/H$. For any fixed
	reductive decomposition $\g=\hh\oplus\mm$, the following
	assertions are equivalent.
	\begin{enumerate}
		\item The connection $\nabla$ is complete.

		\item For every $v\in\mm$,
		\begin{equation}\label{eq:red-image}
			(\Id_{\mm}+\rR_v)\mm+[\hh,v]=\mm.
		\end{equation}

		\item For every $v\in\mm$ and every
		$\lambda\in\R\setminus\{0\}$,
		\[
			\ker(\rR_v^*-\lambda\Id_{\mm^*})
			\cap[\hh,v]^\circ=\{0\}.
		\]

		\item For every $v\in\mm$, the endomorphism
		$\widehat{\rR}_v$ is nilpotent, or equivalently,
		$\rR_v^n(\mm)\subseteq E_v$.

		\item We have $\g=\hh+\rr$ and, for some composition
		series $\FC$ of $\rr$ as in \eqref{eq:flag},
		\[
			\tr(\rR_{u_{\mm}})
			=\Tflag(u)-\tr(\ad_u)+\tr(\ad_{u_{\hh}}|_{\hh}),
			\qquad \forall u\in\rr.
		\]
	\end{enumerate}
\end{corollary}

\begin{proof}
	\textit{$\mathrm{(i)}\Leftrightarrow \mathrm{(ii)}$.}
	By \eqref{eq:red-evaluation},
	\[
	q_v(\g)=(\Id_{\mm}+\rR_v)\mm+[\hh,v].
	\]
	The equivalence follows from Theorem~\ref{thm:main}.

	\medskip
	\noindent\textit{$\mathrm{(ii)}\Leftrightarrow \mathrm{(iii)}$.}
	For $t\ne0$, we have $\rR_{tv}=t\rR_v$ and
	$[\hh,tv]=[\hh,v]$. Taking annihilators gives
	\[
	\begin{aligned}
		q_{tv}(\g)^\circ
		&=\ker(\Id_{\mm^*}-t\rR_v^*)\cap[\hh,v]^\circ\\
		&=\ker\bigl(\rR_v^*-t^{-1}\Id_{\mm^*}\bigr)
		\cap[\hh,v]^\circ.
	\end{aligned}
	\]
	Since $q_{tv}(\g)=\mm$ if and only if $q_{tv}(\g)^\circ=\{0\}$,
	the result follows by taking $\lambda=1/t$.

	\medskip
	\noindent\textit{$\mathrm{(i)}\Leftrightarrow \mathrm{(iv)}$.}
	By \eqref{eq:red-space}, the operator $\widehat A_v$ in
	Theorem~\ref{thm:main} is $\widehat{\rR}_v$. Since
	$\dim(\mm/E_v)\leq n$, we have
	\[
	\widehat{\rR}_v\text{ is nilpotent}
	\ \Longleftrightarrow\
	(\widehat{\rR}_v)^n=0
	\ \Longleftrightarrow\
	\rR_v^n(\mm)\subseteq E_v.
	\]

	\medskip
	\noindent\textit{$\mathrm{(i)}\Leftrightarrow \mathrm{(v)}$.}
	For $u\in\g$, $w\in\hh$ and $v\in\mm$, reductivity and
	\eqref{eq:nomizu-reductive} give
	\[
	[u,w]_{\hh}=[u_{\hh},w],\qquad
	[u,v]_{\mm}=\L_u v-\rR_{u_{\mm}}v.
	\]
	These are the two diagonal blocks of $\ad_u$ relative to
	$\g=\hh\oplus\mm$. Taking traces, we obtain
	\[
	\tr(\ad_u)=\tr(\ad_{u_{\hh}}|_{\hh})
	+\tr(\L_u)-\tr(\rR_{u_{\mm}}).
	\]
	Theorem~\ref{thm:trace} now gives the equivalence.
\end{proof}

\Needspace{6\baselineskip}
\begin{corollary}[Maximal geodesic interval]\label{cor:red-interval}
	Let $v\in\mm$ and denote by $\Lambda_v^+$ and $\Lambda_v^-$
	the sets of positive and negative real eigenvalues of
	$\widehat{\rR}_v$, respectively. Then
	\begin{equation}\label{eq:spectral-time}
		I_v=\left(
		\sup_{\lambda\in\Lambda_v^+}\frac{-1}{\lambda},\,
		\inf_{\lambda\in\Lambda_v^-}\frac{-1}{\lambda}
		\right),
	\end{equation}
	where $\sup\varnothing=-\infty$ and $\inf\varnothing=+\infty$.
\end{corollary}

\begin{proof}
	By Lemma~\ref{lem:eliminate},
	\[
	q_{tv}(\g)\ne\mm
	\quad\Longleftrightarrow\quad
	t=-\frac{1}{\lambda}
	\quad\text{for some }\lambda\in\Lambda_v^+\cup\Lambda_v^-.
	\]
	By Proposition~\ref{prop:rank}, $I_v$ is the connected
	component of $\{t\in\R\mid q_{tv}(\g)=\mm\}$ containing $0$.
	This gives \eqref{eq:spectral-time}.
\end{proof}

\Needspace{6\baselineskip}
\begin{corollary}[Trace criterion for an ideal complement]\label{cor:red-ideal}
	If $\mm$ is an ideal of $\g$, then
	\[
	\nabla\text{ is complete}
	\quad\Longleftrightarrow\quad
	\tr(\rR_v)=0\quad\text{for all }v\in\mm.
	\]
\end{corollary}

\begin{proof}
	Let $K$ be the simply connected Lie group with Lie algebra
	$\mm$, acting on $G/H$ through the homomorphism $K\to G$
	induced by the inclusion $\mm\hookrightarrow\g$.
	Since $\mm$ is an ideal and $G$ is connected,
	\[
	\g=\Ad_g\hh\oplus\mm,\qquad \forall g\in G.
	\]
	Thus every $K$-orbit is open and every stabilizer is discrete.
	Since $G/H$ is connected, the action is transitive and the
	orbit map $K\to G/H$, $k\mapsto k\cdot o$, is a covering.

	The pullback of $\nabla$ is the left-invariant connection
	associated with $u\bullet v=\bb(u,v)$. Completeness is
	preserved in both directions under a covering. The result
	follows from Segal's criterion \eqref{eq:segal}.
\end{proof}

\subsection{Two counterexamples to the ordinary trace identity}
The next two examples show that, for a general reductive
complement, neither $\tr(\rR_v)=0$ for all $v\in\mm$ nor
$\tr(\L_u)=\tr(\ad_u)$ for all $u\in\g$ is necessary or
sufficient for completeness.

\begin{example}[Traceless right multiplications and an incomplete connection]
	\label{ex:halfplane}
	Let $G$ be the group of affine transformations
	\[
	(x,y)\longmapsto(ax,a^2y+bx+c),
	\qquad \forall a>0,\quad \forall b,c\in\R.
	\]
	It acts transitively on the half-plane $x>0$ and preserves
	its standard flat connection. The stabilizer $H$ of $o=(1,0)$
	consists of the shears $(x,y)\mapsto(x,y+b(x-1))$.

	Let $(e_1,e_2)$ be the standard basis of $\R^2$. In the
	affine Lie algebra, put
	\[
	X=(\operatorname{diag}(1,2),0),\qquad
	Y=(0,e_2),\qquad T=(E_{21},-e_2).
	\]
	Then $\hh=\R T$ and
	\[
	[X,Y]=2Y,\qquad [X,T]=T-Y,\qquad [T,Y]=0.
	\]
	Since $[T,X]=Y-T$ and $[T,Y-T]=0$, the subspace
	$\mm=\Vect(X,Y-T)$ is an $\Ad(H)$-invariant complement
	of $\hh$. We identify $X$ and $Y-T$ with $e_1$ and $e_2$,
	respectively, via $\Phi_e\circ q$.

	For $v=xe_1+ye_2$, we have $\L_Xv=xe_1+2ye_2$ and
	$\L_{Y-T}v=-xe_2$. Hence
	\[
	\rR_v=\begin{pmatrix}x&0\\2y&-x\end{pmatrix},
	\qquad \tr(\rR_v)=0.
	\]
	Moreover, $\tr(\L_u)=\tr(\ad_u)$ for all $u\in\g$, since
	both traces equal $3$ on $X$ and vanish on $Y$ and $T$.

	If $x\ne0$, then $[\hh,v]=\R e_2=E_v$ and
	$\widehat{\rR}_v$ acts by multiplication by $x$ on
	$\mm/E_v$. If $x=0$, then $\rR_v^2=0$. In both cases,
	\eqref{eq:spectral-time} gives
	\[
	I_v=\{t\in\R\mid 1+tx>0\}.
	\]
	In particular, $\gamma_{-e_1}(t)=(1-t,0)$ is defined only on
	$(-\infty,1)$. Every geodesic tangent at $o$ to the fixed line
	$\R e_2$ is complete. This line has no $H$-invariant complement,
	since the linear parts of the shears preserve no other line.

	This example also shows how the composition series affects
	the weighted trace. Here $\rr=\g$. Consider the two series
	\[
	\FC:\quad 0\subset F_1\subset\Vect(T,Y)\subset\g,
	\qquad F_1=\R Y\quad\text{or}\quad F_1=\R(T+Y).
	\]
	In both cases $(k_1,k_2,k_3)=(1,0,1)$. For each series,
	take the adapted section $s$ with $s(e_1)=X$ and $s(e_2)$
	as indicated below. Since
	\[
	q_v(X)=(1+x,2y),\qquad q_v(Y)=e_2,\qquad
	q_v(T+Y)=(1+x)e_2,
	\]
	we obtain
	\[
	\begin{array}{cccccc}
		\toprule
		F_1 & s(e_2) & \Tflag(X) & \tr(\L_X)-\Tflag(X)
		& D_s(v) & \Pflag(v)\\
		\midrule
		\R Y     & Y   & 2 & 1 & 1+x     & (1+x)^2\\
		\R(T+Y)  & T+Y & 1 & 2 & (1+x)^2 & (1+x)^4\\
		\bottomrule
	\end{array}
	\]
	Both polynomials give the same interval $I_v$.
	For the first section, $\tr(\rR_v^s)=x$ follows by
	differentiating $D_s(tv)=1+tx$ at $t=0$. Its image
	$\Vect(X,Y)$ is not $\Ad(H)$-invariant, since $[T,X]=Y-T$.
\end{example}

\Needspace{6\baselineskip}
\begin{example}[A complete connection with a singular restriction]
	\label{ex:tilted}
	Let $H$ be the connected affine group of the line. Its Lie
	algebra $\hh$ has a basis $(D,T)$ with $[D,T]=T$. Denote
	by $\hh_{\mathrm{ab}}$ the additive group of $\hh$.
	The semidirect product $G=H\ltimes\hh_{\mathrm{ab}}$ acts
	transitively on $\hh$ by
	\[
	(a,u)\cdot v=\Ad_a v+u.
	\]
	The standard flat connection on this plane is complete
	and $G$-invariant.

	At $o=0$, the isotropy algebra is $\hh\oplus0$. The diagonal
	subspace $\mm=\{(u,u)\mid u\in\hh\}$ is an
	$\Ad(H)$-invariant complement. Identifying $(u,u)$ with $u$,
	we have $\rR_v(u)=[u,v]$. Thus, for $v=xD+yT$,
	\[
	\rR_v=\begin{pmatrix}0&0\\y&-x\end{pmatrix},
	\qquad \tr(\rR_v)=-x,\qquad
	\det(\Id_{\mm}+t\rR_v)=1-tx.
	\]
	If $x\ne0$, the restriction of $q_{tv}$ to $\mm$ is singular
	at $t=1/x$. Nevertheless,
	\[
	\im\rR_v=[\hh,v]=E_v,\qquad
	\widehat{\rR}_v=0,\qquad \forall v\in\mm.
	\]
	Indeed, $u=(\Id_{\mm}+t\rR_v)u-t\rR_vu$ and
	$-t\rR_vu\in[\hh,v]$. Thus the isotropy supplies the missing
	direction in \eqref{eq:red-image}. If we take the translation
	ideal $0\oplus\hh_{\mathrm{ab}}$ as the complement, all right
	multiplications vanish.

	To compare the traces, write $u=(w,z)\in\g$.
	Relative to $\g=\hh\oplus\hh_{\mathrm{ab}}$, we have
	\[
	\L_u=\ad_w^{\hh},\qquad
	\ad_u=
	\begin{pmatrix}
		\ad_w^{\hh}&0\\
		\ad_z^{\hh}&\ad_w^{\hh}
	\end{pmatrix},
	\]
	where $\ad_w^{\hh}(v)=[w,v]$. Thus $\tr(\ad_u)=2\tr(\L_u)$.
	Since $\g$ is solvable, we may take a composition series
	$\FC$ of $\rr=\g$ through the translation ideal.
	Only the factors in this ideal contribute to $\Tflag$, so
	\[
	\Tflag(u)=\tr(\ad_w^{\hh})=\tr(\L_u),
	\qquad \forall u=(w,z)\in\g.
	\]
	In particular, for $u=(D,0)$,
	\[
	\Tflag(u)=\tr(\L_u)=1,\qquad \tr(\ad_u)=2.
	\]
	This explains the role of the weights in Theorem~\ref{thm:trace}.
\end{example}

\section{Symmetric spaces}\label{sec:sym}

We use the canonical complement of a symmetric pair. The symmetry
makes the Nomizu product commutative and allows us to test
nilpotence on the entire tangent space.

Let $(G,H)$ be a symmetric pair with involution $\sigma$, so that
\[
(G^\sigma)^\circ\subseteq H\subseteq G^\sigma,\qquad
G^\sigma=\{g\in G\mid\sigma(g)=g\},
\]
where $(G^\sigma)^\circ$ is the identity component of $G^\sigma$.
We also denote by $\sigma$ its differential at $e$. The canonical
reductive decomposition is
\[
\g=\hh\oplus\mm,\qquad
\hh=\ker(\sigma-\Id),\qquad \mm=\ker(\sigma+\Id).
\]
Since $[\hh,\mm]\subseteq\mm$ and $[\mm,\mm]\subseteq\hh$,
the \emph{transvection algebra}
\[
\ttt=\hh_0\oplus\mm,\qquad \hh_0=[\mm,\mm],
\]
is the ideal of $\g$ generated by $\mm$. In particular,
$q(\ttt)=V$.

Recall that Nomizu's correspondence \cite{Nomizu} identifies
the $G$-invariant connections on $G/H$ with the $H$-equivariant
bilinear products $\bb:\mm\times\mm\to\mm$. For the product
associated with $\nabla$, write
\[
u\bullet v=\bb(u,v)=\bb_u(v),\qquad \forall u,v\in\mm.
\]
Since $[\mm,\mm]\subseteq\hh$, the torsion and curvature
of $\nabla$ at $o$ are given by
\[
\begin{aligned}
	T^\nabla_o(u,v)&=\bb(u,v)-\bb(v,u),\\
	R^\nabla_o(u,v)&=[\bb_u,\bb_v]-\ad_{[u,v]}|_{\mm}.
\end{aligned}
\]
Thus $\nabla$ is torsion-free if and only if the product is
commutative. The flatness condition \cite[Corollary~4.4]{ABB}
takes the form
\begin{equation}\label{eq:sym-flat}
	[\bb_u,\bb_v]=\ad_{[u,v]}|_{\mm},
	\qquad \forall u,v\in\mm.
\end{equation}

In what follows, $\nabla$ is flat and torsion-free.
By commutativity,
\[
\rR_u=\bb_u=\L_u,\qquad \forall u\in\mm.
\]

\subsection{The transvection algebra}
The proof uses two consequences of completeness. No irreducible
factor can contribute only part of its dimension, and all composition
series yield the same weighted trace.

\begin{corollary}[Nilpotence of the transvection algebra]
	\label{lem:transvections}
	If $\nabla$ is complete, then $\ttt$ admits a central series
	of $\sigma$-stable ideals. In particular, $\ttt$ is nilpotent.
\end{corollary}

\begin{proof}
	By Corollary~\ref{cor:radical}, $\g=\hh+\rr$. Since
	$\sigma(\rr)=\rr$, we have $\mm=(\Id-\sigma)\g\subseteq\rr$.
	Hence $\ttt\subseteq\rr$ is solvable.

	Let $F\subsetneq\ttt$ be a $\sigma$-stable ideal of $\ttt$.
	We show that $B=\ttt/F$ contains a $\sigma$-stable central
	line. For the induced involution on $B$ and the projection
	\[
	\pi_F:B\longrightarrow V/q(F),\qquad
	\pi_F(x+F)=q(x)+q(F),
	\]
	we have
	\[
	\ker\pi_F=(\hh_0+F)/F=\ker(\sigma-\Id_B),
	\qquad \pi_F\circ\sigma=-\pi_F.
	\]

	Every irreducible $\ttt$-submodule $A\subseteq B$ occurs
	as a factor immediately above $F$ in some composition series.
	Since $d_i=\dim A$ and $k_i=\dim\pi_F(A)$ for this factor,
	Corollary~\ref{prop:unit} gives
	\begin{equation}\label{eq:sym-rank}
		\dim\pi_F(A)\in\{0,\dim A\}.
	\end{equation}

	\medskip
	\noindent\textit{Case 1. $\sigma A=A$.}
	By \eqref{eq:sym-rank}, $\sigma|_A=\pm\Id_A$.
	For $u\in\mm$, the map $\ad_u$ interchanges the two
	eigenspaces of $\sigma$ and preserves $A$. Hence
	$[\mm,A]=0$. Since $\mm$ generates $\ttt$, $A$ is central in $B$.
	Irreducibility gives $\dim A=1$.

	\medskip
	\noindent\textit{Case 2. $\sigma A\ne A$.}
	The irreducible submodules $A$ and $\sigma A$ intersect
	trivially. Neither can lie in the fixed subspace of $\sigma$, since
	$\sigma A\ne A$. By \eqref{eq:sym-rank}, both project injectively
	onto the same subspace $\pi_F(A)=\pi_F(\sigma A)$.

	Refine the chain through $F$ and the inverse image of
	$A\oplus\sigma A$ in $\ttt$. Compare the two resulting
	composition series differing only in the order
	of $A$ and $\sigma A$ in $A\oplus\sigma A$. The first factor
	has weight $1$ and the second has weight $0$. Both weighted
	traces equal $\tr\circ\L$ by Proposition~\ref{thm:det}.
	If $D_x$ denotes the action of $x$ on $A$, then its action on
	$\sigma A$ is conjugate via $\sigma$ to $D_{\sigma x}$. Cancelling
	the common terms in the two traces gives
	\[
	\tr(D_x)=\tr(D_{\sigma x}),\qquad \forall x\in\ttt.
	\]
	By Lemma~\ref{lem:irreducible}, the $D_x$ commute. Since
	$x+\sigma x\in\hh_0=[\mm,\mm]$, it follows that
	\[
	D_{\sigma x}=-D_x,\qquad \tr(D_x)=0.
	\]

	If $\dim A=1$, then $D_x=0$ for all $x\in\ttt$.
	For $0\ne a\in A$, the line $\R(a+\sigma a)$ is central
	and $\sigma$-stable.

	Suppose that $\dim A=2$. By \eqref{eq:rotation}, we have
	$D_x=b(x)J$, where $J^2=-\Id_A$ and $0\ne b\in\ttt^*$.
	For $0\ne a\in A$, put
	\[
	a_+=a+\sigma a,\qquad a_-=Ja-\sigma(Ja).
	\]
	Since $D_{\sigma x}=-D_x$,
	\[
	[x,a_+]=b(x)a_-,\qquad [x,a_-]=-b(x)a_+.
	\]
	Thus $A'=\Vect(a_+,a_-)$ is an irreducible real plane.
	But $\sigma a_+=a_+$ and $\sigma a_-=-a_-$, so
	$\dim\pi_F(A')=1$, contrary to \eqref{eq:sym-rank}.

	Starting with $F=0$ and taking the inverse image of the
	central line at each step gives a $\sigma$-stable series
	\[
	0=F_0\subset F_1\subset\cdots\subset F_m=\ttt,
	\qquad [\ttt,F_i]\subseteq F_{i-1}.
	\qedhere
	\]
\end{proof}

\subsection{Nilpotence of multiplication operators}
\begin{corollary}[Completeness criterion]\label{cor:symmetric}
	Let $\nabla$ be a $G$-invariant flat torsion-free connection
	on a symmetric space $G/H$. The following assertions are
	equivalent.
	\begin{enumerate}
		\item\label{sym:complete} The connection $\nabla$ is complete.
		\item\label{sym:solvable} The transvection algebra $\ttt$ is
		solvable and $\tr(\bb_u)=0$ for every $u\in\mm$.
		\item\label{sym:nilpotent} The transvection algebra $\ttt$ is
		nilpotent and $\tr(\bb_u)=0$ for every $u\in\mm$.
		\item\label{sym:operators} The endomorphism $\bb_u$ is
		nilpotent for every $u\in\mm$.
	\end{enumerate}
\end{corollary}

\begin{proof}
	\textit{$\mathrm{(i)}\Rightarrow \mathrm{(iii)}\Rightarrow \mathrm{(ii)}$.}
	By Corollary~\ref{lem:transvections}, $\ttt$ is nilpotent.
	Thus every $\ad_x|_{\ttt}$, $x\in\ttt$, induces a nilpotent
	endomorphism on each factor of a composition series $\FC$
	of $\ttt$. By Proposition~\ref{thm:det},
	\[
	\tr(\bb_u)=\tr(\L_u)=\Tflag(u)=0,
	\qquad \forall u\in\mm.
	\]
	This proves $\mathrm{(iii)}$, which implies $\mathrm{(ii)}$.

	\medskip
	\noindent\textit{$\mathrm{(ii)}\Rightarrow \mathrm{(i)}$.}
	Since $\hh_0=[\mm,\mm]$, we have
	$\tr(\L_x)=0$ for all $x\in\ttt$.
	Let $\FC=(F_i)$ be a composition series of $\ttt$ and put
	$\sigma\FC=(\sigma F_i)$. Since $q\circ\sigma=-q$, both
	series have the same $d_i$ and $k_i$. The map $\sigma$
	identifies the action of $x$ on the factors of $\sigma\FC$
	with that of $\sigma x$ on the factors of $\FC$. Hence
	\begin{equation}\label{eq:opposite}
		\theta_{\sigma\FC}(x)=\Tflag(\sigma x)=-\Tflag(x),
		\qquad \forall x\in\ttt,
	\end{equation}
	because $\Tflag$ vanishes on $\hh_0$.

	Set $P=\Pflag P_{\sigma\FC}$. By \eqref{eq:derivative}
	and \eqref{eq:opposite},
	\[
	(dP)_\xi(q_\xi(x))
	=-2\bigl(\Tflag(x)+\theta_{\sigma\FC}(x)\bigr)P(\xi)
	=0,\qquad \forall x\in\ttt,\quad \forall \xi\in V.
	\]
	Since $q(\ttt)=V$, we have $q_\xi(\ttt)=V$ near $0$.
	Thus $P=P(0)=1$ near $0$ and hence on $V$ by polynomiality.
	In particular, $\Pflag>0$ on $V$. By \eqref{eq:interval},
	$I_\xi=\R$ for every $\xi\in V$, so $\nabla$ is complete.

	\medskip
	\noindent\textit{$\mathrm{(i)}\Rightarrow \mathrm{(iv)}$.}
	By Corollary~\ref{lem:transvections}, $\ttt$ is nilpotent.
	We give a direct proof that every $\L_x$, $x\in\ttt$, is
	nilpotent (compare \cite[Corollary~7.5]{Baues}). For fixed
	$x$, the proof of Lemma~\ref{lem:flow}, with
	$A=\L_x$ and $b=q(x)$, gives $\eta\in V$ such that
	$t\mapsto\varphi_t^x(\eta)$ is polynomial. By
	\eqref{eq:orbit-equiv}, for every $y\in\ttt$,
	\[
	 e^{t\L_x}q_\eta(y)
	 =q_{\varphi_t^x(\eta)}\bigl(e^{t\ad_x}y\bigr).
	\]
	The right-hand side is polynomial in $t$ because
	$\ad_x|_{\ttt}$ is nilpotent. By Theorem~\ref{thm:main}
	and Lemma~\ref{lem:flag}, $q_\eta(\ttt)=V$. Choosing preimages
	of a basis of $V$ shows that $e^{t\L_x}$ is a matrix polynomial.
	Its derivatives of sufficiently high order vanish at $0$,
	so $\L_x$ is nilpotent. Take $x=u\in\mm$ to obtain the claim
	for $\bb_u$.

	\medskip
	\noindent\textit{$\mathrm{(iv)}\Rightarrow \mathrm{(i)}$.}
	For every $v\in\mm$, commutativity gives
	\[
	q_v|_{\mm}=\Id_{\mm}+\rR_v=\Id_{\mm}+\bb_v.
	\]
	This map is invertible since $\bb_v$ is nilpotent.
	Hence $q_v(\g)=\mm$ for all $v\in\mm$, and
	Theorem~\ref{thm:main} gives completeness.
\end{proof}

\Needspace{6\baselineskip}
\begin{corollary}[Simultaneous triangularization]\label{cor:sym-triangular}
	If $\nabla$ is complete, there is a basis of $\mm$ in which
	all the operators $\bb_u$, $u\in\mm$, are strictly upper
	triangular. In particular, for $n=\dim\mm$,
	\[
	\bb_{u_1}\cdots\bb_{u_n}=0,
	\qquad \forall u_1,\ldots,u_n\in\mm.
	\]
\end{corollary}

\begin{proof}
	By the proof of Corollary~\ref{cor:symmetric}, every element
	of the Lie algebra $\L(\ttt)\subseteq\End(\mm)$ is nilpotent.
	Engel's theorem gives a common strictly upper triangular
	form. Any product of $n$ such matrices is zero.
\end{proof}

\Needspace{6\baselineskip}
\begin{example}[A complete nonassociative product]\label{ex:sym}

	Let $G$ be the simply connected Lie group with Lie algebra
	$\g=\Vect(e_1,e_2,e_3,h)$ and nonzero brackets
	\[
	[e_1,e_2]=h,\qquad [h,e_1]=-e_3.
	\]
	The involution $\sigma(h)=h$, $\sigma(e_i)=-e_i$ gives
	$H=\exp(\R h)$ and $\mm=\Vect(e_1,e_2,e_3)$.
	Define a commutative product on $\mm$ by
	\[
	e_1\bullet e_1=e_2,\qquad e_2\bullet e_2=e_3,
	\]
	with all other products zero. The isotropy generator
	$\ad_h|_{\mm}=-E_{31}$ is a derivation. Moreover,
	\[
	[\bb_{e_1},\bb_{e_2}]
	=[E_{21},E_{32}]=-E_{31}=\ad_h|_{\mm},
	\qquad \bb_{e_3}=0.
	\]
	The product is commutative and satisfies \eqref{eq:sym-flat},
	so the associated connection is flat and torsion-free. For $u=xe_1+ye_2+ze_3$,
	\[
	\bb_u=\begin{pmatrix}0&0&0\\x&0&0\\0&y&0\end{pmatrix},
	\qquad \bb_u\bb_v\bb_w=0,\qquad
	\bb_{e_2}\bb_{e_1}=E_{31}\ne0.
	\]
	Thus $\nabla$ is complete and the bound $n=3$ in
	Corollary~\ref{cor:sym-triangular} is sharp. The product is
	nonassociative, since
	\[
	(e_1\bullet e_1)\bullet e_2=e_3,\qquad
	e_1\bullet(e_1\bullet e_2)=0.
	\]
	The canonical connection has nonzero curvature, since
	$R^{\nabla^0}_o(e_1,e_2)e_1=-[h,e_1]=e_3$.
\end{example}

\Needspace{6\baselineskip}
\begin{example}[The positive definite cone]\label{ex:cone}

	Let $\mathcal S_r^{++}(\R)$ be the cone of positive definite
	matrices in the space $\mathcal S_r(\R)$ of real symmetric
	matrices. Under the identification
	\[
	\GL_r^+(\R)/\SO_r(\R)\longrightarrow\mathcal S_r^{++}(\R),
	\qquad g\SO_r(\R)\longmapsto gg^\top,
	\]
	the standard flat connection corresponds to the product
	\cite[Example~5.14]{ABB}
	\[
	u\bullet v=uv+vu,\qquad u,v\in\mm=\mathcal S_r(\R).
	\]
	Since $\bb_{I_r}=2\Id_{\mm}$, the connection is incomplete
	by Corollary~\ref{cor:symmetric}.

	In an orthonormal eigenbasis of $v$, write
	$v=\operatorname{diag}(\mu_1,\ldots,\mu_r)$.
	For $S_{ij}=E_{ij}+E_{ji}$, we have
	\[
	[\so_r(\R),v]=\Vect\{S_{ij}\mid i<j,\ \mu_i\ne\mu_j\},
	\qquad \rR_v(S_{ij})=(\mu_i+\mu_j)S_{ij}.
	\]
	Hence $E_v=[\so_r(\R),v]$. The classes of the $S_{ij}$
	with $i\leq j$ and $\mu_i=\mu_j$ form a basis of $\mm/E_v$.
	On these classes $\widehat{\rR}_v$ acts by $2\mu_i$.
	Corollary~\ref{cor:red-interval} gives
	\[
	I_v=\{t\in\R\mid 1+2t\mu_i>0,\quad i=1,\ldots,r\}.
	\]
	Indeed, $\Phi_e(q(v))=2v$ and $\gamma_v(t)=I_r+2tv$.
	For $v=-I_r$, we obtain $I_v=(-\infty,1/2)$.
\end{example}

\section{Compact homogeneous spaces}\label{sec:compact}

Let $G$ be connected and $M=G/H$ compact. We study the
completeness of a $G$-invariant flat torsion-free connection
$\nabla$ on $M$ for the given action of $G$. Neither $G$ nor
$H$ is assumed to be compact.

Denote by $\aut(M,\nabla)$ the Lie algebra of vector fields
whose local flows preserve $\nabla$. Recall that Yagi
\cite[Theorem~1.2]{Yagi1970} defined an associative product on
$\aut(M,\nabla)$ by
\begin{equation}\label{eq:yagi}
	X\cdot Y=-\nabla_Y X,\qquad \forall X,Y\in\aut(M,\nabla).
\end{equation}
This product is compatible with the Lie bracket, that is,
$X\cdot Y-Y\cdot X=[X,Y]$. For every $p\in M$, the isotropy
algebra $\{X\in\aut(M,\nabla)\mid X_p=0\}$ is a left ideal.

For the given action, \eqref{eq:field} yields a Lie algebra
homomorphism
\[
\iota:\g\longrightarrow\aut(M,\nabla),\qquad
\iota(u)=u^\#.
\]
By \eqref{eq:initial},
\[
u^\#\cdot v^\#=\Au(v^\#),\qquad
(u^\#\cdot v^\#)_o=-\Phi_e\bigl(\L_u q(v)\bigr).
\]
The action is \emph{almost effective} if its kernel is discrete,
or equivalently, if $\iota$ is injective. If the action is
almost effective and $\iota(\g)$ is closed under \eqref{eq:yagi},
Yagi's construction \cite[Proposition~2.3]{Yagi1970} induces
a compatible associative product on $\g$ given by
\[
	(u\cdot v)^\#=-\nabla_{v^\#}u^\#,\qquad
	q(u\cdot v)=\L_u q(v).
\]
In particular, $\g\cdot\hh\subseteq\hh$. For this product to
descend to $\g/\hh$, one also needs $\hh\cdot\g\subseteq\hh$.

When $H=\{e\}$, the bi-invariant flat torsion-free
connections on $G$ correspond bijectively to compatible
associative products on $\g$
\cite[Proposition~2.5 and Theorem~2.6]{Yagi1970},
\cite[Proposition~4.5]{ABB}.

For compact $M=G/H$, Yagi \cite[Theorem~2.4]{Yagi1970}
used the identity component of the full affine transformation
group to realize $M$ as an $\mathcal A$-space with its canonical
connection. If $\nabla$ is complete, $M$ is a quotient of the
Lie group of a nilpotent associative algebra by a discrete
subgroup \cite[Theorem~6.4]{Yagi1970}. Here \emph{nilpotent}
means that all products of some fixed length vanish.

Recall also that a compact homogeneous flat affine manifold is
complete if and only if it admits a parallel volume form
\cite{GH}, \cite[Corollary~4.5]{Baues}. In the complete case, Baues identifies
$\aut(M,\nabla)$ with an associative algebra of nilpotent matrices
and shows that an infinitesimal affine transformation with a zero
vanishes identically \cite[Proposition~3.5 and Corollary~3.7]{Baues}.
By Engel's theorem these matrices are simultaneously strictly upper
triangular, so the associative algebra itself is nilpotent.

\subsection{Parallel densities and completeness}
To express the volume condition in terms of the given action,
recall that $\Adbar_a q(u)=q(\Ad_a u)$ for $a\in H$.
A positive density at $o$ extends to a $G$-invariant density
$\mu$ on $M$ if and only if $|\det(\Adbar_a)|=1$ for all $a\in H$.
Writing $\Lie_X$ for the Lie derivative along $X$, we obtain
from \eqref{eq:initial}
\begin{equation}\label{eq:density}
	0=(\Lie_{u^\#}\mu)_o
	=(\nabla_{u^\#}\mu)_o-\tr(\L_u)\mu_o,
	\qquad \forall u\in\g.
\end{equation}
Since the $u^\#_o$ span $T_oM$ and $\nabla\mu$ is $G$-invariant,
\[
\nabla\mu=0\quad\Longleftrightarrow\quad
\tr(\L_u)=0,\qquad \forall u\in\g.
\]

\Needspace{6\baselineskip}
\begin{corollary}[Completeness criterion]\label{cor:compact}
	Let $G/H$ be compact and let $\nabla$ be a $G$-invariant
	flat torsion-free connection on $G/H$. The following
	assertions are equivalent.
	\begin{enumerate}
		\item\label{cp:complete} The connection $\nabla$ is complete.

		\item\label{cp:det} For every $u\in\g$ and $a\in H$,
		\[
		\tr(\L_u)=0,\qquad |\det(\Adbar_a)|=1.
		\]

		\item\label{cp:nil} The subalgebra $\hh$ is an ideal of
		$\g$, the Lie algebra $\g/\hh$ is nilpotent and
		$\tr(\L_u)=0$ for every $u\in\g$.

		\item\label{cp:alg} The subalgebra $\hh$ is an ideal of
		$\g$ and the product
		\begin{equation}\label{eq:compact-product}
			q(u)\bullet q(v)=\L_u q(v),\qquad \forall u,v\in\g,
		\end{equation}
		makes $\g/\hh$ a nilpotent associative algebra.
	\end{enumerate}
	In this case, $q(u)\mapsto u^\#$ is an isomorphism of
	associative algebras from $\g/\hh$ onto $\aut(M,\nabla)$.
	If $H$ has finitely many connected components, then
	\[
	\nabla\text{ is complete}
	\quad\Longleftrightarrow\quad
	\tr(\L_u)=0\quad\text{for all }u\in\g.
	\]
\end{corollary}

\begin{proof}
	\textit{$\mathrm{(i)}\Rightarrow \mathrm{(iv)}$.}
	By the result of Baues recalled above, evaluation at $o$ is
	injective on $\aut(M,\nabla)$. Since the fundamental fields
	span $T_oM$, we obtain
	\[
	\iota(\g)=\aut(M,\nabla),\qquad
	\ker\iota=\{u\in\g\mid u^\#_o=0\}=\hh.
	\]
	Thus $\hh$ is an ideal and $q(u)\mapsto u^\#$ is a Lie
	algebra isomorphism. Transporting Yagi's product through
	this isomorphism gives a nilpotent associative product on
	$\g/\hh$. Its expression follows from
	\[
	-\Phi_e\bigl(q(u)\bullet q(v)\bigr)
	=(u^\#\cdot v^\#)_o=-\Phi_e\bigl(\L_u q(v)\bigr).
	\]

	\medskip
	\noindent\textit{$\mathrm{(iv)}\Rightarrow \mathrm{(iii)}$.}
	By \eqref{eq:cocycle},
	\[
	q(u)\bullet q(v)-q(v)\bullet q(u)=q([u,v]).
	\]
	Every iterated bracket is a sum of products of the same
	length. Hence the quotient Lie algebra is nilpotent.
	Moreover, $\L_u$ is left multiplication by $q(u)$, so it
	is nilpotent and $\tr(\L_u)=0$.

	\medskip
	\noindent\textit{$\mathrm{(iii)}\Rightarrow \mathrm{(ii)}$.}
	Since $\hh$ is an ideal and $G$ is connected, the isotropy
	representation extends to $G$ by
	$\Adbar_g q(v)=q(\Ad_g v)$. Write $\ad^V$ for the adjoint
	representation of $V=\g/\hh$. Nilpotence of $V$ gives
	\[
	\det(\Adbar_{\exp u})
	=\det\bigl(e^{\ad^V_{q(u)}}\bigr)
	=e^{\tr(\ad^V_{q(u)})}=1,\qquad \forall u\in\g.
	\]
	Since $G$ is generated by exponentials, this holds on $G$
	and in particular on every component of $H$.

	\medskip
	\noindent\textit{$\mathrm{(ii)}\Rightarrow \mathrm{(i)}$.}
	By \eqref{eq:density}, $M$ admits a $G$-invariant parallel
	positive density $\mu$.
	Put $H^+=\{a\in H\mid\det(\Adbar_a)>0\}$. The covering
	$G/H^+\to G/H$ has degree at most two. On this compact
	homogeneous cover, the pullback of $\mu$ determines a parallel
	volume form. The lifted connection is complete by
	\cite[Corollary~4.5]{Baues}, and so is $\nabla$.

	\medskip
	\noindent
	Finally, suppose that $H/H^\circ$ is finite. The homomorphism
	$\chi:H\to\R$ given by $\chi(a)=\log|\det(\Adbar_a)|$
	satisfies $(d\chi)_e(w)=\tr(\L_w)$ for $w\in\hh$.
	If $\tr\circ\L=0$, then $\chi$ factors through $H/H^\circ$.
	Since $(\R,+)$ has no nontrivial finite subgroup, $\chi=0$.
\end{proof}

\Needspace{10\baselineskip}
\subsection{Classification for a fixed transitive action}
\begin{corollary}[Existence and classification]\label{cor:compact-product}
	A compact homogeneous space $G/H$ admits a complete
	$G$-invariant flat torsion-free connection if and only if
	$\hh$ is an ideal of $\g$ and $\g/\hh$ admits a compatible
	nilpotent associative product.

	In this case, \eqref{eq:compact-product} defines a bijection
	between these connections and these products. If the action
	is almost effective, then $\hh=0$ and the products are
	defined on $\g$ itself.
\end{corollary}

\begin{proof}
	Necessity follows from Corollary~\ref{cor:compact}.
	Conversely, suppose that $\hh$ is an ideal of $\g$ and
	let $\bullet$ be a compatible nilpotent associative product
	on $V=\g/\hh$. Since $G$ is connected, $H^\circ$ is normal
	in $G$. Put
	\[
	N=G/H^\circ,\qquad \Gamma=H/H^\circ.
	\]
	The Lie algebra of $N$ is $V$, and $\Gamma$ is a discrete
	subgroup of $N$ acting by right translations. Thus
	$G/H=N/\Gamma$.

	By Yagi's correspondence, $\bullet$ defines a bi-invariant
	flat torsion-free connection on $N$.
	Since every right multiplication is nilpotent, this
	connection is complete by Segal's criterion \eqref{eq:segal}.
	Right translations by $\Gamma$ preserve it, so it descends
	to a complete $G$-invariant connection on $N/\Gamma$.

	At the origin its Nomizu representation satisfies
	$\L_u\xi=q(u)\bullet\xi$. Thus we recover $\bullet$ by
	\eqref{eq:compact-product}. Conversely, this formula
	determines $\L$ and hence $\nabla$ uniquely.

	If the action is almost effective, then $\iota$ is injective.
	By Corollary~\ref{cor:compact}, $\hh=\ker\iota=0$.
\end{proof}

\Needspace{6\baselineskip}
\begin{corollary}[The torus criterion]\label{cor:torus}
	Let $G/H$ be compact. Assume that at least one of the
	following conditions holds.
	\begin{enumerate}
		\item $G$ is compact.
		\item $H$ has finitely many connected components.
		\item $(G,H)$ is a symmetric pair.
	\end{enumerate}
	Then $G/H$ admits a complete $G$-invariant flat torsion-free
	connection if and only if $H$ is normal in $G$ and the
	quotient group $G/H$ is a torus. The complete connections
	correspond bijectively to the nilpotent commutative
	associative products on $V$.
\end{corollary}

\begin{proof}
	Suppose that such a connection exists. By
	Corollary~\ref{cor:compact}, $\hh$ is an ideal and
	$V=\g/\hh$ is nilpotent. Put $N=G/H^\circ$ and
	$\Gamma=H/H^\circ$ as above.

	Under $\mathrm{(i)}$, $N$ is compact. Under $\mathrm{(ii)}$, the covering
	$N\to G/H$ is finite, so $N$ is again compact.
	In either case, every adjoint operator on $V$ is nilpotent
	and skew-adjoint for an invariant inner product. Hence
	$[V,V]=0$. Under $\mathrm{(iii)}$, this equality follows directly
	from $[\mm,\mm]\subseteq\hh$.

	Thus $N$ is connected and abelian, so $\Gamma$ is normal
	in $N$ and $H$ is normal in $G$. It follows that
	$G/H=N/\Gamma$ is a compact connected abelian Lie group,
	hence a torus.

	Conversely, the zero product on the Lie algebra of a torus
	gives a complete connection. Since $V$ is abelian,
	compatibility is equivalent to commutativity. The bijection
	follows from Corollary~\ref{cor:compact-product}
	(see also \cite{RemmGoze,Segal}).
\end{proof}

\subsection{Examples with disconnected isotropy}
\begin{example}[Two transitive actions on an affine Hopf manifold]
	\label{ex:hopf}
	For $a>1$ and $n\geq2$, consider
	\[
	M_a=(\R^n\setminus\{0\})/\langle a\Id\rangle
	\simeq S^{n-1}\times S^1
	\]
	with the connection induced by the standard flat connection
	on $\R^n\setminus\{0\}$ \cite[Section~6.2]{Goldman}.

	\medskip
	\noindent\textit{(i) The action of $\GL_n^+(\R)$.}
	The fields $u^\#$ and $u^\#\cdot v^\#$ lift to
	$x\mapsto-ux$ and $x\mapsto-uvx$, respectively.
	Hence Yagi's product is ordinary matrix multiplication.
	The isotropy algebra at $[e_1]$ is the left ideal
	$\hh=\{u\mid ue_1=0\}$. It is not a right ideal, since
	\[
	E_{22}\in\hh,\qquad E_{22}E_{21}=E_{21}\notin\hh.
	\]

	\medskip
	\noindent\textit{(ii) The action of $\SL_n(\R)$.}
	This action is also transitive. Its Lie algebra is not
	closed under matrix multiplication, since
	\[
	D=\operatorname{diag}(1,-1,0,\ldots,0)\in\sll_n(\R),
	\qquad \tr(D^2)=2.
	\]
	In the tangent coordinates at $[e_1]$, $\L_u=u$ and hence
	$\tr(\L_u)=0$ for all $u\in\sll_n(\R)$. However,
	\[
	H=\{g\in\SL_n(\R)\mid ge_1=a^j e_1
	\text{ for some }j\in\Z\}.
	\]
	If $ge_1=a^j e_1$, then
	\[
	\Adbar_g=a^{-j}g,\qquad \det(\Adbar_g)=a^{-nj}.
	\]
	Taking $g=\operatorname{diag}(a,a^{-1},1,\ldots,1)$ gives
	$\det(\Adbar_g)=a^{-n}\ne1$. Thus $\nabla$ is incomplete
	by Corollary~\ref{cor:compact}. Indeed, the geodesic lifting
	to $(1-t)e_1$ has maximal interval $(-\infty,1)$, since its
	lift reaches the missing origin at $t=1$.

	For $n=2$, $\hh=\R E_{12}$ is abelian and $\sll_2(\R)$
	is perfect. Any $\Ad(H)$-invariant complement of $\hh$
	would contain $D+bE_{12}$ for some $b\in\R$, and hence
	\[
	[E_{12},D+bE_{12}]=-2E_{12},
	\]
	a contradiction. Thus the complete reducibility hypothesis
	in Corollary~\ref{cor:helm} is essential.
\end{example}

\Needspace{6\baselineskip}
\begin{example}[The compact Heisenberg quotient]\label{ex:nilmanifold}

	Let $\mathcal H_3$ be the Heisenberg group and $\Gamma$
	its integer lattice \cite[Example~5.10]{ABB},
	\[
	\mathcal H_3=
	\left\{\begin{pmatrix}1&a&c\\0&1&b\\0&0&1\end{pmatrix}
	\ \middle|\ a,b,c\in\R\right\},\qquad
	\Gamma=\mathcal H_3\cap\SL_3(\Z).
	\]
	In the basis $p_1=E_{12}$, $q_1=E_{23}$, $z=E_{13}$,
	the only nonzero bracket is $[p_1,q_1]=z$.

	For each $\lambda\in\R$, define a product by
	\[
	p_1\bullet_\lambda q_1=(1+\lambda)z,\qquad
	q_1\bullet_\lambda p_1=\lambda z,
	\]
	with all other products of basis vectors zero. Its
	commutator is the Lie bracket, and all triple products
	vanish. Thus $\bullet_\lambda$ is compatible, associative
	and nilpotent.

	By Corollary~\ref{cor:compact-product}, these products give
	distinct complete $\mathcal H_3$-invariant flat torsion-free
	connections on $\mathcal H_3/\Gamma$. For $\lambda=0$,
	the lifted connection is the standard flat connection in
	the coordinates $(a,b,c)$.

	The quotient is compact and its fundamental group
	$\Gamma$ is nonabelian. Hence it is not a torus.
	Here $\mathcal H_3$ is noncompact and $\Gamma$ is infinite
	and discrete.
\end{example}

\section{Fixed velocities and complete reducibility}\label{sec:fixed}

We first assume only that $G/H$ is reductive. For a $G$-invariant
flat torsion-free connection $\nabla$, consider
geodesics through $o$ whose initial velocities are fixed by $H$.
Set
\[
W=V^H=\{\xi\in V\mid\Adbar_a\xi=\xi
\text{ for all }a\in H\}.
\]
For $\xi\in W$ and $w\in\hh$, we have $\L_w\xi=\adbar_w\xi=0$.
Thus $\L_u\xi$ depends only on $q(u)$, and we may define
\[
	\rR_\xi q(u)=\L_u\xi,\qquad
	F_\xi=\Id_V+\rR_\xi,\qquad D(\xi)=\det F_\xi.
\]
Here $\rR_\xi$ acts on all of $V$. By \eqref{eq:cyclic},
$D_\xi=E_\xi=0$ and $\widehat A_\xi=\rR_\xi$. Since
$q_\xi=F_\xi\circ q$, Proposition~\ref{prop:rank} gives
\[
I_\xi=\comp_0\{t\in\R\mid D(t\xi)\ne0\}.
\]
If $q(\rr)=V$, then $q_\xi\circ s=F_\xi$ for every section
$s:V\to\rr$ of $q|_{\rr}$. Each minor in \eqref{eq:minors}
satisfies $M_I(\xi)=D(\xi)M_I(0)$. Hence
\[
D_s(\xi)=D(\xi),\qquad \Pflag(\xi)=D(\xi)^2,
\qquad \forall\xi\in W.
\]

Write $\g^H=\{u\in\g\mid\Ad_a u=u\text{ for all }a\in H\}$.
For any reductive decomposition $\g=\hh\oplus\mm$, the
isomorphism $q|_{\mm}:\mm\to V$ is $H$-equivariant. Hence
$q(\g^H)=W$. To compare the two traces in Segal's criterion, put
\[
\chi(u)=\tr(\L_u)-\tr(\ad_u),\qquad \forall u\in\g.
\]

\Needspace{6\baselineskip}
\begin{proposition}[Fixed initial velocities]\label{prop:fixed}
	The following assertions are equivalent.
	\begin{enumerate}
		\item\label{fixed:lines} $I_\xi=\R$ for every $\xi\in W$.
		\item\label{fixed:det} $D(\xi)=1$ for every $\xi\in W$.
		\item\label{fixed:trace} $\tr(\rR_\xi)=0$ for every $\xi\in W$.
		\item $\rR_\xi$ is nilpotent for every $\xi\in W$.
	\end{enumerate}
\end{proposition}

\begin{proof}
	Fix $u\in\g^H$. Since $[u,\hh]=0$, the map $\ad_u$
	induces an endomorphism $B_u$ of $V$ with
	$\tr(B_u)=\tr(\ad_u)$. By \eqref{eq:cocycle},
	\[
	\rR_{q(u)}q(v)=\L_v q(u)=\L_u q(v)-q([u,v]).
	\]
	Thus $\rR_{q(u)}=\L_u-B_u$ and $\tr(\rR_{q(u)})=\chi(u)$.

	By \eqref{eq:equivariance}, $q_\xi(u)\in W$ for $\xi\in W$.
	The flow $\varphi_t^u$ of $\xi\mapsto q_\xi(u)$ therefore
	preserves $W$. Since $q_\xi=F_\xi\circ q$,
	\eqref{eq:orbit-equiv} gives
	\[
	F_{\varphi_t^u(\xi)}=e^{t\L_u}F_\xi e^{-tB_u},\qquad
	D(\varphi_t^u(\xi))=e^{t\chi(u)}D(\xi).
	\]
	Differentiating at $t=0$ yields
	\begin{equation}\label{eq:fixed-derivative}
		(dD)_\xi(q_\xi(u))=\chi(u)D(\xi),\qquad
		\forall u\in\g^H,\quad \forall \xi\in W.
	\end{equation}

	\smallskip
	\noindent\textit{$\mathrm{(i)}\Rightarrow \mathrm{(iii)}$.}
	Since $D$ has no zeros on $W$, Lemma~\ref{lem:flow}
	applied to \eqref{eq:fixed-derivative} gives $\chi(u)=0$.
	Since $q(\g^H)=W$, we get $\tr(\rR_\xi)=0$ for every $\xi\in W$.

	\smallskip
	\noindent\textit{$\mathrm{(iii)}\Rightarrow \mathrm{(ii)}$.}
	We have $\chi|_{\g^H}=0$. Near $0$, the map
	$q_\xi|_{\g^H}:\g^H\to W$ remains surjective. Thus
	\eqref{eq:fixed-derivative} gives $dD=0$ near $0$.
	Since $D$ is a polynomial and $D(0)=1$, we get $D\equiv1$.

	\smallskip
	\noindent\textit{$\mathrm{(ii)}\Leftrightarrow \mathrm{(iv)}$ and $\mathrm{(ii)}\Rightarrow \mathrm{(i)}$.}
	For each $\xi\in W$, the identity
	$D(t\xi)=\det(\Id_V+t\rR_\xi)=1$ for all $t\in\R$
	is equivalent to $\rR_\xi$ having characteristic polynomial
	$\lambda^n$. It also gives $I_\xi=\R$.
\end{proof}

\subsection{When fixed initial velocities suffice}
We now determine when these geodesics suffice to test
completeness. For the rest of this section, assume that
\begin{equation}\label{eq:cr}
	\Ad(H)\text{ acts completely reducibly on }\g.
\end{equation}
Thus every $H$-invariant subspace of $\g$ has an $H$-invariant
complement. In particular, $G/H$ is reductive.
Condition \eqref{eq:cr} holds whenever $H$ is compact.
For a prehomogeneous affine representation with reductive
stabilizer, Baues proves that transitivity forces the characteristic
character to be trivial \cite[Corollary~8.22]{Baues}. Its
differential is $\chi$. Baues also proves converses under additional
cohomological or algebraicity hypotheses
\cite[Corollaries~8.23 and~8.26]{Baues}. Here the weighted trace
criterion gives the converse under \eqref{eq:cr} alone.

\Needspace{6\baselineskip}
\begin{corollary}[Completeness criterion]\label{cor:fixed}
	Under \eqref{eq:cr}, the following assertions are equivalent.
	\begin{enumerate}
		\item The connection $\nabla$ is complete.
		\item The geodesic $\gamma_\xi$ is complete for every $\xi\in V^H$.
		\item $\tr(\L_u)=\tr(\ad_u)$ for every $u\in\g$.
	\end{enumerate}
	In particular, if $V^H=0$, every $G$-invariant flat
	torsion-free connection on $G/H$ is complete.
\end{corollary}

\begin{proof}
	The implication $\mathrm{(i)}\Rightarrow \mathrm{(ii)}$ is immediate.

	\proofstep{1}{$\mathrm{(ii)}\Leftrightarrow \mathrm{(iii)}$}
	Since $\tr(\rR_{q(u)})=\chi(u)$ for $u\in\g^H$,
	Proposition~\ref{prop:fixed} gives $\mathrm{(ii)}\Leftrightarrow\chi|_{\g^H}=0$.
	By \eqref{eq:equivariance}, $\chi$ is $H$-invariant.
	If $\chi\ne0$, an $H$-invariant complement of $\ker\chi$
	maps isomorphically onto the trivial $H$-module $\R$.
	It lies in $\g^H$. Thus $\chi|_{\g^H}=0\Leftrightarrow\chi=0$.

	\proofstep{2}{A Levi subalgebra in $\hh$}
	Assume $\mathrm{(iii)}$. Choose an $H$-invariant Levi subalgebra
	$\s$ of $\g$ by \cite[Proposition~I.2]{KroetzNeeb}
	(see also \cite{Mostow}). Whitehead's first lemma gives
	a solution $\eta\in V$ of
	\[
	q(u)=\L_u\eta,\qquad \forall u\in\s.
	\]
	The kernel $K=\bigcap_{u\in\s}\ker\L_u$ is $H$-invariant
	by \eqref{eq:equivariance}. Since $V\simeq\mm$ is completely
	reducible, take the unique solution $\eta$ in an
	$H$-invariant complement of $K$. For $a\in H$, $\Adbar_a\eta$
	is a solution in the same complement. Thus $\eta\in W$,
	so $D(-\eta)=1$ by Step~1 and Proposition~\ref{prop:fixed}. Hence
	\[
	F_{-\eta}q(u)=q(u)-\L_u\eta=0\qquad \forall u\in\s.
	\]
	Since $F_{-\eta}$ is invertible, $q(\s)=0$. Thus
	\[
	\s\subseteq\hh,\qquad \g=\hh+\rr.
	\]
	\proofstep{3}{The central ideal $\dd$}
	Set
	\begin{equation}\label{eq:subspaces}
		\nn=[\g,\rr],\qquad \cc=\hh\cap\rr,\qquad
		\dd=\hh\cap\nn.
	\end{equation}
	We prove centrality using only \eqref{eq:cr}.
	The centralizer $Z=\{u\in\g\mid[u,\dd]=0\}$ is
	$H$-invariant. Let $U$ be an $H$-invariant complement
	of $Z$. Since $\dd\subseteq\hh$, we have $[\dd,U]\subseteq U$.
	Every $\ad_w$ with $w\in\dd\subseteq\nn$ is nilpotent
	\cite[Proposition~4.15]{Neeb}. If $U\ne0$, Engel's theorem
	gives a nonzero vector in $U\cap Z$, a contradiction.
	Thus $\dd$ lies in the center $\zz(\g)$ of $\g$.

	\proofstep{4}{The weighted trace}
	Refine $0\subseteq\dd\subseteq\nn\subseteq\rr$ to a
	composition series $\FC$ of $\rr$, omitting repetitions.
	Since $\ker(q|_{\nn})=\dd$, each factor between $\dd$
	and $\nn$ has $k_i=d_i$. For $u\in\rr$, $\ad_u$ vanishes
	on $\dd$ and induces zero on $\g/\nn$. Hence
	\[
	\Tflag(u)=\tr_{\nn/\dd}(\ad_u)
	=\tr(\ad_u)=\tr(\L_u),\qquad \forall u\in\rr.
	\]
	Since $\g=\hh+\rr$, Theorem~\ref{thm:trace} gives $\mathrm{(i)}$.
\end{proof}

If $G$ is unimodular, $\mathrm{(iii)}$ reduces to $\tr(\L_u)=0$ for
all $u\in\g$. By \eqref{eq:density}, this is equivalent to
$\nabla\mu=0$ for any given $G$-invariant positive density $\mu$.

\subsection{Complementary ideals and irreducible isotropy}
An ideal $\aaa$ is \emph{complementary} to $\hh$ if
$\g=\hh\oplus\aaa$. Suppose $\g=\hh+\rr$. With the notation
of \eqref{eq:subspaces}, write $\rr=(\cc+\nn)\oplus U$.
Then $\aaa=\nn\oplus U$ satisfies
\begin{equation}\label{eq:intersection}
	[\g,\aaa]\subseteq\nn\subseteq\aaa,\qquad
	\g=\hh+\aaa,\qquad \hh\cap\aaa=\dd.
\end{equation}
Thus $\dd=0$ gives a solvable complementary ideal.

Every complementary ideal $\aaa$ is $\Ad(H)$-invariant since
$G$ is connected. By \eqref{eq:nomizu-reductive}, the
$G$-invariant flat torsion-free connections on $G/H$ correspond
to the $H$-equivariant compatible left-symmetric products on
$\aaa$ \cite{Nomizu}, \cite[Proposition~2.31]{Burde}.
Put $\iota=q|_{\aaa}$ and $\ell_u(v)=u\bullet v$. Then
\begin{equation}\label{eq:product}
	\begin{aligned}
		u\bullet v&=\iota^{-1}\bigl(\L_u\iota(v)\bigr),
		&&\forall u,v\in\aaa,\\
		\iota^{-1}\circ\L_{w+u}\circ\iota
		&=\ad_w|_{\aaa}+\ell_u,
		&&\forall w\in\hh,\quad \forall u\in\aaa.
	\end{aligned}
\end{equation}
By Corollary~\ref{cor:red-ideal} and Segal's criterion \eqref{eq:segal},
$\nabla$ is complete if and only if every right multiplication
$\rR_v$ on $\aaa$ is nilpotent.

\Needspace{6\baselineskip}
\begin{proposition}[Solvable complementary ideals]\label{prop:complements}
	Assume \eqref{eq:cr}.
	\begin{enumerate}
		\item A solvable ideal complementary to $\hh$ exists
		if and only if $\g=\hh+\rr$ and $\dd=0$.

		\item Fix one such ideal $\aaa$. Then $\nn\subseteq\aaa$,
		and all such ideals are precisely the graphs
		\[
		\aaa_f=S_f(\aaa),\qquad S_f(u)=u+f(u),\qquad
		f\in\Hom(\aaa,\cc),\quad f|_{\nn}=0.
		\]

		\item For a fixed connection, let $\bullet$ and
		$\bullet_f$ be the products on $\aaa$ and $\aaa_f$
		given by \eqref{eq:product}. Then
		\begin{equation}\label{eq:change}
			S_f^{-1}\bigl(S_f(u)\bullet_f S_f(v)\bigr)
			=u\bullet v+[f(u),v],\qquad \forall u,v\in\aaa.
		\end{equation}
		The right multiplications $\rR_v$ and
		$\rR^{\,f}_{S_f(v)}$ have the same characteristic
		polynomial.
	\end{enumerate}
\end{proposition}

\begin{proof}
	\textup{(i)}
	Sufficiency follows from \eqref{eq:intersection}.
	Conversely, let $\aaa$ be a solvable complementary ideal.
	By Step~3 in the proof of Corollary~\ref{cor:fixed}, $\dd$ is central.
	For an $H$-invariant complement $C$ of $\dd$ in $\cc$,
	we have $[\hh,C]\subseteq C\cap\dd=0$. Thus $[\hh,\cc]=0$.
	Since $\aaa\subseteq\rr$, we have $\rr=\cc\oplus\aaa$ and
	\[
	\g=\hh+\rr,\qquad
	\nn=[\hh+\aaa,\cc+\aaa]\subseteq\aaa,\qquad
	\dd=\hh\cap\nn=0.
	\]

	\smallskip
	\noindent\textup{(ii)}
	Every complement of $\cc$ in $\rr$ is the graph of a unique
	linear map $f:\aaa\to\cc$. If the graph is an ideal, the argument in
	$\mathrm{(i)}$ shows that it contains $\nn$. Conversely, a
	graph containing $\nn=[\g,\rr]$ is an ideal. Since
	$\nn\subseteq\aaa$, containment is equivalent to
	$f|_{\nn}=0$.

	\smallskip
	\noindent\textup{(iii)}
	Since $q\circ S_f=\iota$ and $f(u)\in\hh$, we have
	\[
	q\bigl(S_f(u)\bullet_f S_f(v)\bigr)
	=\L_{u+f(u)}q(v)=q\bigl(u\bullet v+[f(u),v]\bigr).
	\]
	Applying $\iota^{-1}$ gives \eqref{eq:change}, since $[f(u),v]\in\aaa$.

	Choose composition series $\FC$ and $\FC'$ of $\rr$
	passing through $\aaa$ and $\aaa_f$, respectively.
	Since both ideals contain $[\rr,\g]$, we have, for $u\in\rr$,
	\[
	\Tflag(u)=\tr(\ad_u|_{\aaa})
	=\tr(\ad_u)=\tr(\ad_u|_{\aaa_f})
	=\theta_{\FC'}(u).
	\]
	By Corollary~\ref{cor:equalflags}, $\Pflag=P_{\FC'}$.
	In each series, $k_i=d_i$ up to the chosen ideal and
	$k_i=0$ thereafter. Hence \eqref{eq:minors} gives
	\[
	\det(\Id_{\aaa}+t\rR_v)^2
	=\Pflag(tq(v))=P_{\FC'}(tq(v))
	=\det(\Id_{\aaa_f}+t\rR^{\,f}_{S_f(v)})^2.
	\]
	The determinants agree since both equal $1$ at $t=0$.
	Hence the characteristic polynomials coincide.
\end{proof}

\Needspace{6\baselineskip}
\begin{corollary}[Irreducible isotropy]\label{cor:irreducible}
	Assume \eqref{eq:cr}. Suppose that the action of $G$ on
	$G/H$ is almost effective and that $V$ is an irreducible
	$H$-module. Then $G/H$ admits a complete $G$-invariant
	flat torsion-free connection if and only if $\hh$ has an
	abelian complementary ideal. In this case, the complete
	connection is unique.
\end{corollary}

\begin{proof}
	Suppose that $\nabla$ is complete. By Corollary~\ref{cor:radical},
	$\g=\hh+\rr$. Almost effectiveness gives $\dd=0$, since
	$\dd$ is a central ideal contained in $\hh$.
	Proposition~\ref{prop:complements} yields a solvable
	complementary ideal $\aaa\simeq V$. The derived algebra
	$[\aaa,\aaa]$ is a proper $H$-invariant subspace of $\aaa$.
	Hence $[\aaa,\aaa]=0$.

	Conversely, the zero product on an abelian complementary
	ideal $\aaa$ gives a complete connection by \eqref{eq:product}.
	For uniqueness, fix this ideal and let $\bullet$ be the
	product induced by any complete connection. Since $\aaa$ is
	abelian, $\bullet$ is commutative. By Segal's criterion \eqref{eq:segal},
	$\L_u=\rR_u$ is nilpotent. Moreover,
	$[\L_u,\L_v]=\L_{[u,v]}=0$. By Engel's theorem,
	\[
	K=\bigcap_{u\in\aaa}\ker\L_u\ne0.
	\]
	Equivariance makes $K$ invariant under $H$. Thus $K=\aaa$
	and the product is zero. Uniqueness follows from
	\eqref{eq:product}.
\end{proof}

The examples in Section~\ref{sec:red} show that a reductive
decomposition alone does not suffice in Corollary~\ref{cor:fixed}.
\begin{enumerate}
	\item In Example~\ref{ex:halfplane}, $V^H=\R e_2$ and
	$\chi=0$. Every geodesic with initial velocity in $V^H$
	is complete, whereas $I_{-e_1}=(-\infty,1)$.
	\item In Example~\ref{ex:tilted}, $\nabla$ is complete
	and the trace identity fails, since
	\[
	\tr(\L_{(D,0)})=1,\qquad \tr(\ad_{(D,0)})=2.
	\]
\end{enumerate}

\Needspace{6\baselineskip}
\begin{example}[Changing the complementary ideal]\label{ex:fixed-graphs}

	Let $H=\SO_2(\R)$ act on $\aaa=\R\oplus\R^2$ by
	$a\cdot(t,x)=(t,ax)$ and put $G=H\ltimes\aaa$.
	On $G/H\simeq\aaa$, consider the standard flat connection.
	Since $\g$ is solvable, $\rr=\g$. We have
	\[
	V^H=\R\oplus0,\qquad
	\nn=0\oplus\R^2,\qquad
	\cc=\hh=\R J,\qquad
	J=\begin{pmatrix}0&-1\\1&0\end{pmatrix}.
	\]
	The product on the translation ideal $\aaa$ is zero.
	The map $f:\aaa\to\cc$ given by $f(t,x)=tJ$ vanishes
	on $\nn$. Thus $\aaa_f$ is another complementary ideal.

	For $u=(t,x)$ and $v=(s,y)$, formula \eqref{eq:change} gives
	\[
	\rR_v u=0,\qquad
	S_f^{-1}\rR^{\,f}_{S_f(v)}S_f(u)=(0,tJy).
	\]
	In the standard basis of $\aaa$, for $y=(y_1,y_2)$,
	\[
	S_f^{-1}\rR^{\,f}_{S_f(v)}S_f
	=\begin{pmatrix}
		0&0&0\\
		-y_2&0&0\\
		y_1&0&0
	\end{pmatrix}.
	\]
	Both right multiplications have characteristic polynomial
	$\lambda^3$. For $y\ne0$, their ranks are $0$ and $1$,
	respectively.
\end{example}
\section{Perfect Lie algebras and Helmstetter's theorem}\label{sec:perfect}

Throughout this section $[\g,\g]=\g$ and $n=\dim(G/H)>0$.
We first consider arbitrary closed subgroups $H$.

Since the trace of a commutator vanishes, every finite-dimensional
representation of $\g$ is traceless. In particular, the Nomizu
representation $\L$ of a $G$-invariant flat torsion-free connection
satisfies
\[
\tr(\L_u)=\tr(\ad_u)=0,\qquad \forall u\in\g.
\]
We show below that the weighted trace in Theorem~\ref{thm:trace}
also vanishes.
Thus the Lie algebras $\g$ and $\hh$ alone determine completeness.

\Needspace{6\baselineskip}
\begin{corollary}[Completeness for a perfect Lie algebra]\label{cor:perfect}
	For any $G$-invariant flat torsion-free connection $\nabla$
	on $G/H$, we have
	\[
	\nabla\text{ is complete}
	\quad\Longleftrightarrow\quad
	\g=\hh+\rr.
	\]
	Thus, for a fixed pair $(G,H)$, either all such connections
	are complete or none is.

	If $G/H$ is compact, the following assertions hold.
	\begin{enumerate}
		\item No $G$-invariant flat torsion-free connection on
		$G/H$ is complete.
		\item If $H$ has finitely many connected components,
		$G/H$ admits no $G$-invariant flat torsion-free connection.
	\end{enumerate}
\end{corollary}

\begin{proof}
	Let $\g=\s\ltimes\rr$ be a Levi decomposition.
	Since $\g$ is perfect and $\s$ is semisimple,
	\[
	\g=[\g,\g]=[\s,\s]+[\s,\rr]+[\rr,\rr]
	=\s+[\g,\rr].
	\]
	As $[\g,\rr]\subseteq\rr$ and $\s\cap\rr=0$, we obtain
	\[
	\rr=[\g,\rr].
	\]
	For $u\in\rr$, $\ad_u$ is therefore nilpotent
	\cite[Proposition~4.15]{Neeb}. In particular, $\rr$ is
	nilpotent by Engel's theorem. On each factor of a composition
	series $\FC$ of $\rr$, the induced map $\ad_u^i$ is nilpotent.
	By \eqref{eq:weight},
	\[
	\Tflag(u)=\sum_{i=1}^m\frac{k_i}{d_i}\tr(\ad_u^i)
	=0=\tr(\L_u),\qquad \forall u\in\rr.
	\]
	The equivalence follows from Theorem~\ref{thm:trace}.

	Suppose now that $G/H$ is compact.

	\smallskip
	\noindent\textup{(i)}
	If $\nabla$ were complete, Corollary~\ref{cor:compact}
	would imply that $\hh$ is an ideal of $\g$ and that
	$V=\g/\hh$ is nilpotent. Since $\g$ is perfect,
	\[
	[V,V]=q([\g,\g])=V.
	\]
	A nilpotent Lie algebra with this property is zero,
	contrary to $\dim V>0$.

	\smallskip
	\noindent\textup{(ii)}
	If $H$ has finitely many connected components, the identity
	$\tr(\L_u)=0$ for all $u\in\g$ implies completeness by
	Corollary~\ref{cor:compact}. This contradicts $\mathrm{(i)}$.
\end{proof}

The finiteness hypothesis in Corollary~\ref{cor:perfect}\,\textup{(ii)}
cannot be omitted.
For $n=2$, the compact Hopf manifold in Example~\ref{ex:hopf}
admits an incomplete $\SL_2(\R)$-invariant flat torsion-free
connection. Here $\hh=\R E_{12}$ is abelian. The action of $\Ad(H)$ on
$\sll_2(\R)$ is not completely reducible.

\Needspace{13\baselineskip}
\subsection{The isotropy algebra under complete reducibility}
From now on, assume that $\Ad(H)$ acts completely reducibly
on $\g$, as in \eqref{eq:cr}. Let $\pi:\g\to\g/\rr$ be the
canonical projection. The condition $\g=\hh+\rr$ in
Corollary~\ref{cor:perfect} means that $\pi(\hh)=\g/\rr$.

\begin{corollary}[Structure of the isotropy algebra]\label{cor:perfect-cr}
	Under \eqref{eq:cr}, every $G$-invariant flat torsion-free
	connection on $G/H$ is complete. If such a connection
	$\nabla$ exists, then
	\begin{enumerate}
		\item The derived algebra $[\hh,\hh]$ is a Levi
		subalgebra of $\g$, and
		\begin{equation}\label{eq:levi}
			\hh\cap\rr\subseteq\zz(\g),\qquad
			\pi|_{[\hh,\hh]}:[\hh,\hh]\xrightarrow{\ \simeq\ }\g/\rr.
		\end{equation}
		\item The space $G/H$ admits a $G$-invariant volume
		form, and every such form is $\nabla$-parallel.
	\end{enumerate}
	If the action is almost effective, such a connection
	exists if and only if $\hh$ is a Levi subalgebra of $\g$
	and $\rr$ admits an $H$-equivariant compatible
	left-symmetric product. The correspondence is given by
	\eqref{eq:product}.
\end{corollary}

\begin{proof}
	Since $\tr(\L_u)=\tr(\ad_u)=0$ for all $u\in\g$,
	completeness follows from Corollary~\ref{cor:fixed}.

	\smallskip
	\noindent\textup{(i)}
	Steps~2 and~3 in the proof of Corollary~\ref{cor:fixed}
	show that $\hh$ contains a Levi subalgebra $\s$ of $\g$ and
	$\dd=\hh\cap[\g,\rr]$ is central in $\g$.
	Since $\rr=[\g,\rr]$, we have
	\[
	\dd=\hh\cap\rr,\qquad
	\hh=\s\oplus\dd,\qquad
	[\hh,\hh]=[\s,\s]=\s.
	\]
	Now $\pi|_{\s}:\s\to\g/\rr$ is an isomorphism,
	which proves \eqref{eq:levi}.

	\smallskip
	\noindent\textup{(ii)}
	Since $\g=\hh+\rr$, the map $q|_{\rr}$ induces an
	$H$-equivariant isomorphism $\rr/\dd\simeq V$.
	Both $\rr$ and $\dd$ are ideals of $\g$. Thus the
	adjoint action of $G$ induces a representation
	$\rho:G\to\GL(\rr/\dd)$. Its differential is traceless
	because $\g$ is perfect. Since $G$ is connected,
	\[
	\det\rho(g)=1\quad(g\in G),\qquad
	\det(\Adbar_a)=\det\rho(a)=1\quad \forall a\in H.
	\]
	Hence any volume form at $o$ extends to a $G$-invariant
	volume form $\omega$ on $G/H$. By \eqref{eq:density}
	applied to forms, $\tr(\L_u)=0$ for all $u\in\g$ gives
	$\nabla\omega=0$.

	\smallskip
	Finally, suppose the action is almost effective. Then
	$\hh$ contains no nonzero ideal of $\g$. Thus $\dd=0$
	and $\hh=\s$. Since $\rr$ is now a complementary ideal,
	\eqref{eq:product} gives the required product on $\rr$.
	Conversely, if $\hh$ is a Levi subalgebra and such a product
	is given, the second formula in \eqref{eq:product} defines
	the Nomizu representation of the corresponding connection.
\end{proof}

\Needspace{6\baselineskip}
\begin{proof}[Proof of Corollary~\ref{cor:helm}]
	Since $\g$ is nonzero and perfect, $\g/\rr$ is nonzero
	and semisimple. If a $G$-invariant flat torsion-free
	connection existed, \eqref{eq:levi} would give
	$[\hh,\hh]\simeq\g/\rr$. This is impossible because
	$\hh$ is solvable.
\end{proof}

Taking $H=\{e\}$ recovers Helmstetter's theorem
\cite[Corollary~21]{Helm} that a nonzero perfect Lie algebra
admits no compatible left-symmetric product.
Corollary~\ref{cor:helm} also applies whenever $H$ is compact
and $\hh$ is solvable.

If $\g$ is semisimple, then $\rr=0$. Under \eqref{eq:cr},
the existence of a $G$-invariant flat torsion-free connection
would imply $\g=\hh$ by Corollary~\ref{cor:perfect}.
This contradicts $\dim G/H>0$. See also \cite{Doi} for a
related nonexistence result.

\Needspace{13\baselineskip}
\subsection{Dimension bounds and examples}
\begin{proposition}[Dimension of the isotropy algebra]\label{prop:bounds}
	Assume \eqref{eq:cr} and suppose that the action is almost
	effective. If $G/H$ admits a $G$-invariant flat torsion-free
	connection, then
	\begin{enumerate}
		\item $n\geq2$ and $3\leq\dim\hh\leq n^2-1$.
		\item If $H$ is compact, then $n\geq3$ and
		$3\leq\dim\hh\leq n(n-1)/2$.
		\item If $H$ is compact and $n=3$, the connection is
		unique and
		\[
		(\g,\hh)\simeq
		\bigl(\so_3(\R)\ltimes\R^3,\so_3(\R)\bigr),
		\]
		where $\so_3(\R)$ acts on $\R^3$ by its standard representation.
	\end{enumerate}
	Both upper bounds are sharp.
\end{proposition}

\begin{proof}
	By Corollary~\ref{cor:perfect-cr}, $\g=\hh\ltimes\rr$
	and $V\simeq\rr$. Since $\g$ is nonzero and perfect,
	its Levi subalgebra $\hh$ is nonzero. Hence $\dim\hh\geq3$.

	\smallskip
	\noindent\textup{(i)}
	The kernel $K=\{w\in\hh\mid[w,\rr]=0\}$ of the
	isotropy representation is an ideal of $\hh$ centralizing
	$\rr$. Hence $K$ is an ideal of $\g$ contained in $\hh$,
	so $K=0$ by almost effectiveness. Since $\hh$ is semisimple,
	its action is traceless. Thus $\hh\hookrightarrow\sll(V)$,
	giving $\dim\hh\leq n^2-1$.

	\smallskip
	\noindent\textup{(ii)}
	If $H$ is compact, choose an $H$-invariant inner product
	$\varphi$ on $V$. Then $\hh\hookrightarrow\so(V,\varphi)$,
	so $\dim\hh\leq n(n-1)/2$.

	\smallskip
	\noindent\textup{(iii)}
	For $n=3$, equality holds in $\mathrm{(ii)}$. Hence
	$\hh\simeq\so(V,\varphi)$ acts irreducibly on $V$.
	By Corollary~\ref{cor:irreducible}, $\hh$ has an abelian
	complementary ideal. This ideal lies in $\rr$ and has
	dimension $\dim\rr=3$, so it equals $\rr$. The same
	corollary gives uniqueness.

	\smallskip
	For sharpness, take $G=H\ltimes\R^n$ with
	\[
	H=\SL_n(\R)\quad(n\geq2)
	\qquad\text{or}\qquad H=\SO_n(\R)\quad(n\geq3).
	\]
	In both cases $\hh$ is semisimple and $[\hh,\R^n]=\R^n$,
	so $\g$ is perfect. The standard flat connection on
	$G/H\simeq\R^n$ is $G$-invariant and realizes equality
	in $\mathrm{(i)}$ and $\mathrm{(ii)}$, respectively.
\end{proof}

\Needspace{6\baselineskip}
\begin{example}[Unbounded nilpotency class]\label{ex:free}

	Fix $H=\SO_3(\R)$ and let $s\geq1$ be an integer.
	Let $\rr$ be the free nilpotent Lie algebra of class $s$
	on $E=\R^3$, graded by bracket length,
	\[
	\rr=\bigoplus_{i=1}^s\rr_i,\qquad \rr_1=E.
	\]
	By the universal property of the free nilpotent Lie algebra,
	the standard $H$-action on $E$ extends to an action by automorphisms
	of $\rr$ preserving each $\rr_i$. Let $N$ be the simply connected
	Lie group with Lie algebra $\rr$ and set $G=H\ltimes N$.
	Since $[\hh,\hh]=\hh$ and $[\hh,E]=E$, the derived algebra
	$[\g,\g]$ contains $\hh$ and the generators of $\rr$.
	Thus $\g$ is perfect, with radical $\rr$ since
	$\g/\rr\simeq\so_3(\R)$. The action on $G/H$ is effective
	since $H$ acts faithfully on $E$.

	The grading derivation $D|_{\rr_i}=i\Id_{\rr_i}$ is
	invertible and commutes with $H$. The associated compatible
	left-symmetric product \cite[Corollaries~3.4 and~3.5]{Burde} is
	\[
	u\bullet v=D^{-1}[u,Dv]=\frac{j}{i+j}[u,v],
	\qquad \forall u\in\rr_i,\quad \forall v\in\rr_j.
	\]
	Indeed, the derivation identity gives
	\[
	 D(u\bullet v-v\bullet u)=[u,Dv]+[Du,v]=D[u,v].
	\]
	Thus the product is compatible. Since left multiplication is
	conjugate to the adjoint representation,
	\[
	 \ell_u=D^{-1}\circ\ad_u\circ D,\qquad
	 [\ell_u,\ell_v]=D^{-1}\circ\ad_{[u,v]}\circ D=\ell_{[u,v]},
	\]
	which proves left symmetry. Equivariance follows because $D$
	commutes with $H$. Corollary~\ref{cor:perfect-cr} now gives a
	complete $G$-invariant flat torsion-free connection for every $s$.

	Completeness can also be seen directly from the grading.
	For each $v\in\rr$,
	\[
	  \rR_v(\rr_i)\subseteq\bigoplus_{j>i}\rr_j,
	  \qquad (\rR_v)^s=0.
	\]
	For $s=2$, the algebra is $\rr=E\oplus\Lambda^2 E$ and the
	product reduces to $u\bullet v=\tfrac12[u,v]$. Thus even with
	the compact isotropy group $\SO_3(\R)$ fixed, the nilpotency
	class of the radical is unbounded.
\end{example}






\clearpage
\pdfbookmark[1]{References}{references}

\end{document}